\documentclass[12pt, final]{article}
\usepackage{a4}
\usepackage{amsmath}%
\usepackage{amstext}%
\usepackage{amssymb}%
\usepackage{amsxtra}
\usepackage{graphicx}
\usepackage{showkeys}%
\usepackage{epsfig}%
\usepackage{cite}
\usepackage{tikz}
\usepackage{caption}
\usepackage{float}
\usepackage{longtable}
\usepackage{threeparttable,booktabs,multirow,lscape}
\usepackage{lipsum}
\usepackage{rotating}
\usepackage{multirow}
\usepackage{booktabs}
\usepackage{amsmath}
\usepackage{amssymb}
\usepackage{graphicx}
\usepackage[colorlinks,urlcolor=blue]{hyperref}
\usepackage{graphicx}
\usepackage{subcaption}
\usepackage{listings}%
\usepackage[ruled,vlined]{algorithm2e}
\usepackage{threeparttable,booktabs,multirow,lscape}
\usepackage{graphicx}
\usepackage{subcaption}
\usepackage{algpseudocode}
\makeatletter
\newcommand{\namedlabel}[2]{\def\@currentlabelname{#2}\label{#1}}
\makeatother

\usepackage{soul}
\usepackage{xcolor}
\usepackage[pdftex,dvipsnames]{xcolor}  %
\definecolor{mydarkblue}{rgb}{0, 0, 0.5}
\usepackage{hyperref}
\hypersetup{
    colorlinks=true,
    linkcolor=blue,  
    citecolor=blue,  
    filecolor=magenta,      
    urlcolor=cyan,
}
\usepackage{cleveref}
\usepackage[dvipsnames,svgnames]{xcolor}

\newtheorem{theorem}{Theorem}[section]

\newtheorem{assumption}[theorem]{Assumption}

\newtheorem{corollary}[theorem]{Corollary}

\newtheorem{example}[theorem]{Example}

\newtheorem{lemma}[theorem]{Lemma}

\newtheorem{proposition}[theorem]{Proposition}
\newtheorem{rem}[theorem]{Remark}
\newenvironment{remark}{\rem\rm}{\endrem}

\newcounter{unnumber}

\newtheorem{prf}[unnumber]{Proof.}
\newenvironment{proof}{\prf\rm}{\hfill{$\blacksquare$}\endprf}
\newcommand{\sv}{\mathbf{s}}
\newcommand{\zv}{\mathbf{z}}%
\newcommand{\xv}{\mathbf{x}}%
\newcommand{\yv}{\mathbf{y}}%
\newcommand{\vv}{\mathbf{v}}%
\newcommand{\uv}{\mathbf{u}}%
\newcommand{\dv}{\mathbf{d}}%
\newcommand{\bv}{\mathbf{b}}%
\newcommand{\tv}{\mathbf{t}}%
\newcommand{\R}{\mathbb{R}}%

\DeclareMathOperator*\dist{dist}%

\newcommand{\innerprod}[2]{\left\langle #1, #2 \right\rangle}
\newcommand{\norm}[1]{\left\| #1 \right\|}

\title{Subgradient Methods for a Class of Simple Bilevel Fractional Programs}

\author{Tipsuda Arunrat\thanks{Department of Mathematics, Faculty of Science, Khon Kaen University, Khon Kaen 40002, Thailand, email: tipsuda\_a@kkumail.com},
	\and	
	Nimit Nimana\thanks{Department of Mathematics, Faculty of Science, Khon Kaen University, Khon Kaen 40002, Thailand,
		email: nimitni@kku.ac.th.}%
}
\begin{document}
	\maketitle
	\begin{abstract}
 In this paper, we consider a class of simple bilevel fractional optimization problems in which the outer-level objective is a fractional function with a convex numerator and a concave denominator, and the inner-level objective is convex. We introduce an iterative method that performs separate subgradient steps on the numerator and the denominator of the outer-level objective and on the inner-level objective, without solving any subproblem at each iteration. 
Under suitable assumptions, we show that a subsequence of the generated sequence converges to an optimal solution. Under  additional assumptions, such as weak sharp minima of the inner-level problem or strong convexity of the outer-level problem, we further prove that the entire sequence converges, and we obtain an improved convergence rate for the inner-level function values. In the case where the numerator of the outer-level objective is strongly convex, we also obtain a tighter upper bound on the outer-level function values  and show that, with a modified stepsize, the generated sequence converges to the unique solution without requiring the constraint set to be bounded.
Moreover, we extend the proposed method to the finite-sum-of-ratios setting within a federated framework togeter with an incremental tecnique and derive upper bounds on the objective gaps at both levels. Finally, we present a numerical example to demonstrate the efficiency of the proposed method.
\vspace{0.1cm}
	
	\end{abstract}

\section{Introduction}\label{sec:intro}

In this work, we focus on a class of bilevel optimization problems in which the outer-level objective function is a ratio of two functions. Specifically, let $X_0$ be a nonempty, closed, and convex subset of $\mathbb{R}^n$, let  $f:\mathbb{R}^n\to\mathbb{R}$ be a convex function that is nonnegative on $X_0$, and let $g:\mathbb{R}^n\to\mathbb{R}$ be a concave function that is positive on $X_0$. We are interested in considering the outer-level problem in the form of the constrained fractional optimization problem
\begin{equation}\tag{P}
\label{mainproblem}			\begin{array}{ll}
\mathrm{minimize}\hskip0.2cm\indent  \displaystyle \frac{f(\xv)}{g(\xv)},\\
\mathrm{subject \hskip0.2cm to}\indent \displaystyle  \xv\in X,
\end{array}
\end{equation}
where $X$ is the (nonempty) solution set of the inner-level problem
\begin{equation}\tag{IP}
\label{mainproblem-inner}			\begin{array}{ll}
\mathrm{minimize}\hskip0.2cm\indent  \displaystyle h(\xv),\\
\mathrm{subject \hskip0.2cm to}\indent \displaystyle  \xv\in X_0,
\end{array}
\end{equation} 
and $h:\mathbb{R}^n\to\mathbb{R}$ is a convex function. We denote by $h^*$ the optimal value of the inner-level problem \eqref{mainproblem-inner}, and by $\theta^*$ and $\mathcal{Z}$ the optimal value and the solution set of problem \eqref{mainproblem}, respectively.

\subsection{Simple bilevel optimization}
Bilevel optimization refers to a class of hierarchical problems consisting of two optimization problems, called the outer-level and inner-level problems. This framework is one of the active research areas due to its theoretical significance and broad practical applications, particularly in machine learning \cite{BPN25, EQY25, JAMH23, MS23, PN21, SBY24}.

In the literature, several methods have been proposed to address a specific class of problems, often referred to as simple bilevel optimization problems, in which the outer-level objective is minimized over the solution set of the inner-level problem. Although such problem can be viewed as a constrained optimization problem, its feasible set may lack an explicit or easily computable characterization. Consequently, computing metric projections, applying proximal operators, or even solving subproblems on this implicitly defined feasible set is generally intractable.
In this paper, we focus on first-order (direct) methods designed to solve this class of problems.
One of the earliest such approaches is the minimal norm gradient (MNG) method of Beck and Sabach \cite{BS14} for smooth bilevel optimization problems.
They proved that the generated sequence converges to the unique optimal solution, with a convergence rate of $\mathcal{O}(1/\sqrt{N})$ in terms of the inner objective function, where $N$ is the number of iterations.
However, each iteration of MNG requires constructing half-spaces associated with the gradients of the two objective functions and minimizing the outer-level function over their intersection, which may incur substantial computational cost. To reduce this computational overhead, Sabach and Shtern \cite{SS17} proposed the bilevel gradient sequential averaging method (BiG-SAM), which computes the new iterate as a weighted average of gradient steps of the two  objective functions, and then BiG-SAM operates without requiring complex subproblem solutions. Consequently, BiG-SAM is much simpler than MNG and improves the convergence rate to $\mathcal{O}(1/{N})$. Note that both methods are applicable when the outer objective function is smooth and strongly convex.
More recently, Merchav and Sabach \cite{MS23} proposed the bi-subgradient (Bi-SG) method to address problems in which the outer-level objective is nonsmooth and not necessarily strongly convex. Similar to BiG-SAM, Bi-SG applies a proximal-gradient step to the inner-level function, but replaces the outer-level update with a subgradient step. For a convex outer objective, they proved convergence rates of $\mathcal{O}(1/{N}^\alpha)$ and $\mathcal{O}(1/{N}^{1-\alpha})$ for the inner and outer objectives, respectively, where $\alpha\in(0.5,1)$. Furthermore, the outer rate is improved to $\mathcal{O}(1/{N})$ when the outer objective function is strongly convex. 
In a parallel line of research, regularization-based approaches have been developed for simple bilevel optimization problems \cite{S07, TA77}, together with extensions to problems with finite-sum structures, including incremental methods \cite{AY19, PN21} and federated learning algorithms \cite{BPN25, EQY25}.

\subsection{Fractional programming}
Fractional programming refers to a class of optimization problems whose objective is a ratio of two functions, or a sum or other combination of several such ratios, to be minimized or maximized over a feasible set. This class of problems plays an important role not only in engineering \cite{CYH13, ZBSJ17, ZJ14} but also, particularly, in economics and finance \cite{ADS17, BF74, DKM24, HTX25, KI89, SM17, S97, S19}, where it models the efficiency of resource use, for example, maximizing return-to-risk or profit-to-cost ratios and minimizing cost-to-time ratios. 
However, the coupling between the numerator and the denominator is the main difficulty in solving this problem. Even if the convexity of the numerator and the concavity of the denominator, the resulting ratio is in general nonconvex.
A natural idea is therefore to decouple the ratio. Jagannathan \cite{J66} and Dinkelbach \cite{D67} established a relationship between the considered problem and its associated parametric problem, which decouples the numerator and the denominator and yields a convex subproblem when the numerator is convex and the denominator is concave. Based on this relationship, Dinkelbach's algorithm \cite{D67} solves a sequence of such parametric subproblems while updating the parameter at each iteration. A drawback of this algorithm is that it requires solving a subproblem at each iteration.

To handle the numerator and denominator separately, Bo\c{t} and Csetnek \cite{BC17-2} proposed proximal-gradient algorithms for the problem in which the numerator is proper, convex, and lower semicontinuous, and the denominator is smooth and either concave or convex. The key idea is to apply a proximal step to the numerator and a gradient step to the denominator. 
Nevertheless, evaluating the proximal operator of the numerator generally requires solving a subproblem at each iteration. 
In a similar spirit, Prangprakhon et al. \cite{PFN22} developed an adaptive projected gradient method for the problem in which the numerator is convex and smooth and the denominator is concave and smooth. In contrast to \cite{BC17-2} and owing to the smoothness of the numerator, this method requires no proximal operator, since the gradients of the two functions and the metric projection onto the feasible set are computed separately. However, smoothness of the denominator (in \cite{BC17-2}) or of both functions (in \cite{PFN22}) is essential to these two schemes, which limits their applicability to nonsmooth problems. 
To remove the smoothness requirement, Prangprakhon and Nimana \cite{PN26} proposed subgradient splitting methods for nonsmooth fractional programming with fixed-point constraints, in which the numerator is convex and the denominator is concave. These methods compute subgradient steps for the numerator and the denominator separately.

\subsection{Contributions}
In this work, based on the iterative schemes discussed above, we propose first-order algorithms  for a class of bilevel fractional optimization problems with possibly nonsmooth objective functions. 
The main contributions of this paper are summarized as follows.

   We first propose a subgradient method for solving problem \eqref{mainproblem}.
    Rather than handling the fractional objective directly, we follow Dinkelbach’s approach by updating the scalar parameter to the value of the ratio at the current iterate and working with the resulting parametric difference function.
    The method is a single-loop scheme that evaluates subgradients of the inner objective and of the numerator and denominator of the outer objective separately, combines them using the inner and outer stepsizes, and then projects the estimate onto the simple set $X_0$.
Assuming that the constraint set $X_0$ is bounded and that the stepsizes satisfy appropriate conditions, we analyze the convergence of the objective function values at both levels. Furthermore, by adopting a specific inner stepsize based on a modified Polyak's stepsize, we establish the subsequential convergence of the generated sequence. Moreover, the proposed method achieves
    \begin{align*}
        h_{\mathrm{best}}^N-h^*=\mathcal{O}(1/\sqrt{N^a}) \hspace{2mm} \text{and}\hspace{2mm} \theta_{\mathrm{best}}^N-\theta^*\leq\mathcal{O}(1/N^{1-a}),
    \end{align*}
    where $a\in(0.5,1)$, and $h_{\mathrm{best}}^N$ and $\theta_{\mathrm{best}}^N$ denote the best function values of the inner-level and outer-level objectives, respectively, achieved up to iteration $N$. 
    We use the symbol $\leq$ to emphasize that we obtain only an upper bound on the signed quantity $\theta_{\mathrm{best}}^N-\theta^*$, which may be negative. Under additional assumptions, we obtain the folloeing stronger results.
\begin{itemize}
    \item When the inner-level problem satisfies the weak sharp minima property, we establish the convergence of the whole sequence of iterates to a solution of problem \eqref{mainproblem}. Furthermore, the inner-level convergence rate improves to $\mathcal{O}(1/\sqrt{N})$, while the upper bound for the outer-level objective remains the same.
    
    \item When the outer-level numerator is strongly convex, we prove that the generated sequence converges to the unique solution of problem \eqref{mainproblem} and obtain
    \begin{align*}
        h_{\mathrm{best}}^N-h^*=\mathcal{O}(1/\sqrt{N}) \hspace{2mm} \text{and}\hspace{2mm} \theta_{\mathrm{best}}^N-\theta^*\leq\mathcal{O}(1/N).
    \end{align*}
\end{itemize}
In addition, if we replace the boundedness of the constraint set by assuming strong convexity of the outer-level numerator, along with suitable mild conditions, then we also establish the convergence of the generated sequence to the unique solution.

We further extend the framework to the sum-of-ratios case, in which the ratios are distributed among several users, so that the model applies to multi-user systems.
For this setting, we propose a federated extension of the subgradient method, in which one central server can communicate with multiple users. It should be noted that the central server preserves the privacy of the inner-level function by sharing only the current iterate and a subgradient of the inner-level function at that iterate with the users. Likewise, each user updates its local iterate using its own component functions, without sharing its local information with the other users or the central server. Under suitable stepsize conditions, we analyze the upper bounds on the objective gaps at both levels.

\subsection{Organization}

The remainder of this paper is organized as follows. In the rest of this section (Section \ref{Preliminary}), we provide basic definitions and preliminary results required for our convergence analysis. In Section \ref{SM-section}, we state the basic assumptions for the single-ratio case. Furthermore, we present the proposed algorithm (\nameref{algorithm1}) and analyze the convergence of the objective function values at both levels. Section \ref{SM with Polyak} is divided into three parts: Subsection \ref{General Convergence} establishes the subsequential convergence of the proposed method, whereas Subsections \ref{under Weak Sharp Minima} and \ref{under Strong Convexity} prove the convergence of the whole sequence under weak sharp minima and strong convexity, respectively. In all three subsections, we also derive convergence rates for the inner-level objective and upper bounds on the outer-level objective. In Section \ref{without Boundedness}, we establish the convergence of the proposed method without assuming the boundedness of the constraint set. In Section \ref{Extension}, we extend our study to the sum-of-ratios case, where we state the basic assumptions, introduce the proposed algorithm (\nameref{algorithm2}), and analyze its convergence properties. Section \ref{examples} presents numerical experiments that evaluate the behavior and efficiency of the proposed method. Lastly, Section \ref{sec:conclusion} concludes the paper.

\subsection{Preliminary tools}\label{Preliminary}
In this subsection, we recall some basic definitions, notations, and preliminary results that will be used throughout this paper. Let $\mathbb{R}^n$ be a Euclidean space with inner product $\innerprod{\cdot}{\cdot}$ and its induced norm $\norm{\cdot}$. Let $C$ be a nonempty subset of $\mathbb{R}^n$ and $\xv\in\mathbb{R}^n$. We denote the distance from $\xv$ to $C$ by $\mathrm{dist}(\xv,C):=\inf_{\yv\in C}\|\xv-\yv\|$. If $C$ is bounded, its diameter is defined as  $\mathrm{diam}(C):=\sup\{\|\xv-\yv\|:\xv,\yv\in C\}$. Moreover, if $C$ is closed and convex, there exists a unique $\yv\in C$ satisfying $\|\xv-\yv\|=\mathrm{dist}(\xv,C)$, which is called the metric projection of $\xv$ onto $C$ and denoted by $P_C(\xv)$. Note that $\langle \xv-P_C(\xv),P_C(\xv)-\zv\rangle\geq 0$ for all $\zv\in C$ (see \cite[Lemma 1.2.9]{C12}).	
            
            We next review the definitions of convex functions, strongly convex functions and  subgradients. We refer the reader to the books by Bauschke and Combettes \cite{BC17}, and Beck \cite{BA} for further details.
            Let $f:\mathbb{R}^n\to\mathbb{R}$ be a function. The function $f$ is said to be convex if $f(\alpha \xv+(1-\alpha)\yv)\leq \alpha f(\xv) + (1-\alpha)f(\yv)$ for all $\xv,\yv\in\mathbb{R}^n$ and $\alpha\in[0,1]$, and it is called concave if $-f$ is convex. A vecter $\uv\in\mathbb{R}^n$ is called a subgradient of $f$ at $\xv\in\R^n$ if 
		$f(\yv)\geq f(\xv) +\langle  \yv-\xv,\uv\rangle$ for all $\yv\in\mathbb{R}^n$. 
        We denote the set of all subgradients of $f$ at $\xv$ by $\partial f(\xv)$ and call it by the subdifferential of $f$.  
   In particular, if $f$ is convex, then $\partial f(\xv)\neq\emptyset$ for all $\xv\in\mathbb{R}^n$. If we suppose further that $C$ is bounded, then both  $f(C)$ and $\bigcup_{\xv\in C}\partial f(\xv)$ are bounded (see \cite[Proposition 16.20]{BC17}).
   In addition, $f$ is called $\mu$-strongly convex for some $\mu>0$, if $f(\alpha \xv+(1-\alpha)\yv)\leq \alpha f(\xv) + (1-\alpha)f(\yv) - \frac{\mu}{2}\alpha(1-\alpha)\|\xv-\yv\|^2$ holds for all  $\xv,\yv\in\mathbb{R}^n$ and $\alpha\in[0,1]$. Equivalently, $f$ is $\mu$-strongly convex if and only if
   $\langle \xv-\yv,\uv-\vv\rangle\geq\mu\|\xv-\yv\|^2$, for all $\xv,\yv\in\mathbb{R}^n$, $\uv\in\partial f(\xv)$ and $\vv\in\partial f(\yv)$. 
        
To analyze the convergence behavior of the objective function values, we use the following proposition to provide upper and lower bounds for the partial sums of a sequence of real numbers.

\begin{proposition}\label{int}\cite[Lemma 8.26]{BA}
Let $a$ and $b$ be integers satisfying $a\leq b$ and
let $f:[a-1,b+1]\to\R$ be a continuous nonincreasing real-valued function over $[a-1,b+1]$. Then
\begin{equation*}
    \int_a^{b+1}{f(t)}dt\leq f(a)+f(a+1)+\cdots+f(b)\leq\int_{a-1}^b f(t)dt.
\end{equation*}
\end{proposition}

\begin{remark}\label{int_sum}
 It follows from Proposition \ref{int} that 

  \begin{align*}
    \log(N+1)
    =\int_{1}^{N+1}\frac{1}{t}dt
    \leq \displaystyle\sum_{k=1}^N\frac{1}{k}
    \leq1+\int_{1}^N\frac{1}{t}dt
    =  1+\log(N).
\end{align*}
 Moreover, for every $p>0$ such that $p\neq1$, we have
\begin{align*}
    \dfrac{(N+1)^{1-p}-1}{1-p}=\int_{1}^{N+1}\frac{1}{t^p}dt
    \leq \displaystyle\sum_{k=1}^N\frac{1}{k^{p}} \leq 1+ 
    \int_{1}^N\frac{1}{t^p}dt
    =1+\dfrac{N^{1-p}-1}{1-p}.
\end{align*} 
In addition, if $0<p<1$, then
\begin{align*}
     \frac{\left(\left(\frac{2}{3}\right)^{1-p}-\left(\frac{1}{3}\right)^{1-p}\right)(N+2)^{1-p}}{1-p}\leq\displaystyle\sum_{k=1}^N\frac{1}{k^{p}} \leq \dfrac{N^{1-p}}{1-p}.
\end{align*} 
\end{remark}

In order to prove the convergence result, we usually divide the proof into two cases according to the behavior of a nonnegative sequence: (i) the sequence is nonincreasing, and (ii) the sequence is not nonincreasing. In Case (i), the convergence of the sequence follows directly since it is bounded from below, whereas Case (ii) requires the following proposition as a key tool.

\begin{proposition}\label{prop_tau}\cite[Lemma 3.1]{M08}
    Let $\{a_k\}_{k\geq1}$ be a sequence of real numbers such that there exists a subsequence $\{a_{k_p}\}_{p\geq1}$ of $\{a_k\}_{k\geq1}$ with $a_{k_p}<a_{k_p+1}$ for all $p\geq1$. We consider the sequence of integer $\{\tau(k)\}_{k\geq k_1}$ defined by
       $ \tau(k):=\max\{k_1\leq j\leq k: a_j<a_{j+1}\}$. 
    Then, $\{\tau(k)\}_{k\geq k_1}$ is a nondecreasing sequence satisfying $\lim_{k\to\infty}\tau(k)=\infty$ and, for each $k\geq k_1$, $a_{\tau(k)}\leq a_{\tau(k)+1}$ and $a_k\leq a_{\tau(k)+1}$.
\end{proposition}

Finally, we recall another useful result for the convergence analysis.
\begin{proposition}{\cite[Lemma 11]{P87}}\label{prop_lim}
    Let $\{a_k\}_{k\geq1}$, $\{b_k\}_{k\geq1}$ and $\{c_k\}_{k\geq1}$ be positive real sequences. If $a_{k+1}\leq a_k-b_k+c_k$, for all $k\geq1$, and $\sum_{k=1}^{\infty}c_k<\infty$, then $\lim_{k\to\infty}a_k$ exists and $\sum_{k=1}^{\infty}b_k<\infty$.
\end{proposition}

\section{Algorithm and fundamental results}\label{SM-section}

In this section, we begin by introducing the basic assumptions regarding the problem \eqref{mainproblem} and propose an iterative method to solve this problem, which we call the 
bilevel subgradient splitting method (Bi-SSM).

\begin{assumption} \label{assumption1}
Throughout this section, we assume that
\begin{itemize}
    \item[(A1)]   
    $X_0\subset\R^n$ is a nonempty, 
    compact and convex set, with a metric projection 
    $P_{X_0}(\xv)$ is explicitly computable for all $\xv\in\mathbb{R}^n$.
    \item[(A2)]  
    $f:\R^n\to\R$ is a convex function with $f(\xv)\geq0$ for all $\xv\in X_0$.
    \item[(A3)] 
    $g:\R^n\to\R$ is a concave function with $g(\xv)>0$ for all $\xv\in X_0$.
    \item[(A4)]  
    $h:\R^n\to\R$ is a convex function.
\end{itemize}
\end{assumption}

The compactness of the constraint set $X_0$ together with the convexity (and hence continuity) of the real-valued function $h$ guarantees that $h$ attains its minimum over $X_0$, so that the solution set $X$ of the inner-level problem  is  nonempty (see \cite[Proposition 11.15]{BC17}). Furthermore, we also have $X$ is compact and convex. 
In addition, since $f$ and $g$ are continuous on $\mathbb{R}^n$ and $g$ is strictly positive on $X_0$, the ratio $\frac{f}{g}$ is continuous on $X_0$, and hence on the nonempty compact convex set $X$, which guarantees that the solution set of problem \eqref{mainproblem} is nonempty. 

\vskip0.2cm
    
 The proposed method is summarized in Algorithm \ref{algorithm1}.
 
\begin{algorithm}[H]
	\SetAlgoLined
	\textbf{Initialization}: Choose stepsize sequence $\{\alpha_k\}_{k\geq1}\subset(0,\infty)$ and $\{\beta_k\}_{k\geq1}\subset(0,\infty)$, and an initial point $\xv_1 \in X_0$. 
	
	\textbf{Iterative Step}: Given the current iterate $\xv_{k}\in X_0$ ($k\geq1$), \\ calculate 
    $\displaystyle \theta_{k}:=\frac{f(\xv_{k})}{g(\xv_{k})},$
    and update the next iterate as
    \begin{equation*}
	\xv_{k+1} := P_{X_0}\left[\xv_{k}-\alpha_{k}f{'}(\xv_{k}) 
    -\alpha_{k}\theta_{k}g{'}(\xv_{k})-
    \beta_kh{'}(\xv_{k})
    \right],
	\end{equation*}
where $f{'}(\xv_{k})\in\partial f(\xv_{k})$, $g{'}(\xv_{k})\in\partial (-g)(\xv_{k})$ and $h{'}(\xv_{k})\in \partial h(\xv_{k})$.

	Update $k:=k+1$. 
	\caption{Bilevel Subgradient Splitting Method  (in short, Bi-SSM)}
    \namedlabel{algorithm1}{Bi-SSM} 
\end{algorithm}

Note that, since $X_0$ is compact and $g$ is continuous and strictly positive, the Extreme Value Theorem guarantees that $g$ attains a positive minimum and a finite maximum on $X_0$.
Moreover, $f$ is bounded on $X_0$, and the subdifferentials of $f$, $-g$, and $h$ are nonempty and bounded at every point of $X_0$,
which guarantees the existence of the respective subgradients and hence the well-definedness of \nameref{algorithm1}. These boundedness properties of the objective functions and their subdifferentials are summarized in the following proposition.

\begin{proposition}\label{prop-bdd-G}
The following statements hold:
\begin{itemize}
\item[(i)] There exist $ m_l,m_u>0$ such that $m_l\leq g(\xv)\leq m_u$ for all $\xv\in X_0$.   
    \item[(ii)] There exists a constant $B>0$ such that
    $\left|\frac{f(\xv)}{g(\xv)} - \frac{f(\yv)}{g(\yv)}\right|\leq B$ for all $\xv,\yv\in X_0$.
\item[(iii)] There exists a constant $C>0$ such that 
   $\max\{1,\|h'(\xv)\|\}\leq
    C$, for all $\xv\in X_0$ and $h'(\xv)\in\partial h(\xv)$. 
\item[(iv)] There exists a constant $D>0$ such that 
\begin{align*}
   \|f'(\xv)\|+\frac{f(\xv)}{g(\xv)}\|g'(\xv)\| \leq D, 
\end{align*}
for all $\xv\in X_0$, $f'(\xv)\in\partial f(\xv)$ and $g'(\xv)\in\partial (-g)(\xv)$.
\end{itemize}
\end{proposition}

Next, we define the sequences of best-achieved function values for both levels as
\begin{align*}
    h^N_{\mathrm{best}}:=\min_{1\leq k\leq N}h(\xv_k) \quad\text{and}\quad\theta^N_{\mathrm{best}}:=\min_{1\leq k\leq N}\theta_k,
\end{align*}
for all $N\geq1$. It is clear that the sequences of best-achieved function values are nonincreasing.

\vskip0.2cm

In the following theorem, we derive upper bounds on the gaps between the best-achieved function values at both levels and the corresponding optimal values. 

\begin{theorem}\label{thm1}
    Let $\{\xv_k\}_{k\geq1}$ be a sequence generated by \nameref{algorithm1}. The following statements hold:
    \begin{itemize}
        \item[(i)] For all $N\geq1$, we have 
     \begin{align*}
      h^N_{\mathrm{best}} - h^*
        \leq \frac{ \mathrm{diam}^2(X_0) + 2m_uB\sum_{k=1}^N \alpha_k + 4 D^2 \sum_{k=1}^N \alpha_k^2 + 4C^2 \sum_{k=1}^N\beta_k^2 }{2 \sum_{k=1}^N \beta_k},
    \end{align*}
    and
      \begin{align*}
\theta^N_{\mathrm{best}}-\theta^* \leq \frac{ \mathrm{diam}^2(X_0) + 4 D^2 \sum_{k=1}^N \alpha_k^2 + 4C^2 \sum_{k=1}^N\beta_k^2 }{2 m_l  \sum_{k=1}^N \alpha_k}.  
    \end{align*}
      \item [(ii)] If $\sum_{k=1}^\infty\alpha_k=\infty$,   $\sum_{k=1}^\infty\alpha_k^2<\infty$ and $\sum_{k=1}^\infty\beta_k^2<\infty$, then  $\liminf_{k\to\infty}\theta_k\leq\theta^*.$
    \end{itemize}
\end{theorem}

\begin{proof} \textit{(i)}  
We first note from the property of the metric projection and the definition of $\xv_{k+1}$ that, for all $k\geq1$ and $\zv\in\mathcal{Z}$, 
\begin{align*}
    \innerprod{\xv_k-\alpha_kf'(\xv_k)-\alpha_k\theta_k g'(\xv_k)-\beta_kh'(\xv_k)-\xv_{k+1}}{\xv_{k+1}-\zv}\geq0,
\end{align*}
which implies
    \begin{align*}
       \innerprod{\xv_k-\xv_{k+1}}{\zv-\xv_{k+1}} \leq& \alpha_k\innerprod{f{'}(\xv_k)}{\zv-\xv_{k+1}} +
       \alpha_k\theta_k\innerprod{g{'}(\xv_k)}{\zv-\xv_{k+1}}\\
       & + \beta_k\innerprod{h'(\xv_k)}{\zv-\xv_{k+1}}.
    \end{align*}
    Thus, we derive that
    \begin{align}\label{eq1}
        \norm{\xv_{k+1}-\zv}^2
        =& \norm{\xv_k-\zv}^2 - \norm{\xv_k-\xv_{k+1}}^2 +  2\innerprod{\xv_k-\xv_{k+1}}{\zv-\xv_{k+1}} \nonumber\\
        \leq&
       \norm{\xv_k-\zv}^2 - \norm{\xv_k-\xv_{k+1}}^2 + 2\alpha_k\innerprod{f'(\xv_k)+\theta_kg'(\xv_k)}{\zv-\xv_k}\nonumber\\
       &+ 2\beta_k\innerprod{h'(\xv_k)}{\zv-\xv_k}+ 2\alpha_k\innerprod{f'(\xv_k)+\theta_k g'(\xv_k)}{\xv_k-\xv_{k+1}}\nonumber\\
       & + 2\beta_k\innerprod{h'(\xv_k)}{\xv_k-\xv_{k+1}},
       \end{align}
    for all $k\geq1$ and $\zv\in\mathcal{Z}$. By using Young's inequality, we note that  $$2\alpha_k\innerprod{f'(\xv_k)+\theta_k g'(\xv_k)}{\xv_k-\xv_{k+1}} \leq 4\alpha_k^2(\norm{f'(\xv_k)}+\theta_k\norm{g'(\xv_k)})^2 + \frac{1}{4}\norm{\xv_k-\xv_{k+1}}^2,$$ 
  and 
  $$2\beta_k\innerprod{h'(\xv_k)}{\xv_k-\xv_{k+1}} \leq  4 \beta_k^2\norm{h'(\xv_k)}^2 + \frac{1}{4}\norm{\xv_k-\xv_{k+1}}^2,$$ for all $k\geq1$.
  
  Applying these relations and the subgradient inequalities to the first two inner products in inequality \eqref{eq1} yields that
    \begin{align*}
        \norm{\xv_{k+1}-\zv}^2 
       \leq& \norm{\xv_k-\zv}^2 -\frac{1}{2}\norm{\xv_k-\xv_{k+1}}^2
     + 2 \alpha_k (f(\zv)-\theta_k g(\zv)) \\
       & +2\beta_k(h^*-h(\xv_k))
        + 4 D^2\alpha_k^2 + 4C^2\beta_k^2,
    \end{align*}
   for all $k\geq1$ and $\zv\in\mathcal{Z}$, where the constants $C$ and $D$ are defined in Proposition \ref{prop-bdd-G}.
    Rearranging terms and summing both sides from $k=1$ to $N$, we obtain that
\begin{equation}\label{eq1.1}
        \sum_{k=1}^N\beta_k(h(\xv_k)-h^*) \leq \frac{1}{2}\norm{\xv_1-\zv}^2 + g(\zv)\sum_{k=1}^N\left|\theta_k-\theta^*\right|\alpha_k+2D^2\sum_{k=1}^N\alpha_k^2+2C^2\sum_{k=1}^N\beta_k^2,
    \end{equation}
    for all $\zv\in\mathcal{Z}$,
    which leads to
     \begin{align*}
       h^N_{\mathrm{best}} - h^*
        \leq \frac{ \mathrm{diam}^2(X_0) + m_uB\sum_{k=1}^N \alpha_k + 2 D^2 \sum_{k=1}^N \alpha_k^2 + 2C^2 \sum_{k=1}^N\beta_k^2 }{\sum_{k=1}^N \beta_k}.
    \end{align*}
    
    Similarly, we also have that
    \begin{equation}\label{eq2}
        g(\zv) \sum_{k=1}^N\alpha_k \left(\theta_k-\theta^*\right)\leq \frac{1}{2}\norm{\xv_1-\zv}^2+ 2 D^2\sum_{k=1}^N\alpha_k^2+ 2C^2\sum_{k=1}^N\beta_k^2,
    \end{equation}
    for all $\zv\in\mathcal{Z}$,
which yields 
\begin{align*}
\theta^N_{\mathrm{best}}-\theta^* \leq \frac{ \mathrm{diam}^2(X_0) + 2 D^2 \sum_{k=1}^N \alpha_k^2 + 2C^2 \sum_{k=1}^N\beta_k^2 }{m_l  \sum_{k=1}^N \alpha_k}.  
    \end{align*}
\textit{(ii)} Assume that $\sum_{k=1}^\infty\alpha_k=\infty$,   $\sum_{k=1}^\infty\alpha_k^2<\infty$ and $\sum_{k=1}^\infty\beta_k^2<\infty$ and suppose to the contrary that $\liminf_{k\to\infty}\theta_k>\theta^*$. Then, there exist $\epsilon>0$ and $K\in\mathbb{N}$ such that $\theta_k-\theta^*\geq\epsilon$ for all $k\geq K$. It follows from inequality  \eqref{eq2}  that, for all $N\geq K$, 
\begin{align*}
 \epsilon\sum_{k=K}^N\alpha_k
 &\leq \sum_{k=K}^N \alpha_k(\theta_k-\theta^*) \\
 &= \frac{1}{m_l}\left(\frac{1}{2}\norm{\xv_1-\zv}^2+ 2 D^2\sum_{k=1}^N\alpha_k^2+ 2C^2\sum_{k=1}^N\beta_k^2\right)-\sum_{k=1}^{K-1}\alpha_k(\theta_k-\theta^*),
\end{align*}
Since the terms on the right-hand side 
are summable, taking the limit as $N \to \infty$ yields
$\infty=\epsilon\sum_{k=K}^\infty\alpha_k<
\infty$, 
which is a contradiction. Hence, 
$\liminf_{k\to\infty}\theta_k\leq\theta^*$, as desired. 
\end{proof}

Since the sequence $\{\xv_k\}_{k\geq1}$ generated by \nameref{algorithm1} is guaranteed to lie in $X_0$, we have $h(\xv_k)-h^*\geq0$ for all $k\geq1$. This verifies inequality \eqref{eq2} and establishes Theorem \ref{thm1}\textit{(ii)}, namely, $\liminf_{k\to\infty}\theta_k\leq\theta^*$ under suitable stepsize choices.
However, the convergence of the sequence $\{h(\xv_k)\}_{k\geq1}$ to $h^*$ is not yet guaranteed.
One difficulty in analyzing the proposed algorithm is that the generated sequence $\{\xv_k\}_{k\geq1}$ need not belong to the set $X$. Consequently, owing to the bilevel structure, the nonnegativity of $\theta_k-\theta^*$ cannot be guaranteed for all $k\geq1$.
Although Proposition \ref{prop-bdd-G} bounds $|\theta_k-\theta^*|$ by $B$, the right-hand side of inequality \eqref{eq1.1} is not necessarily summable. Moreover, a diminishing stepsize $\{\beta_k\}_{k\geq1}$ alone is not sufficient to guarantee that $\{h(\xv_k)\}_{k\geq1}$ converges to $h^*$ or that $\{\xv_k\}_{k\geq1}$ converges to an optimal solution of problem \eqref{mainproblem}.

\section{Convergence with modified Polyak's stepsize Rule}\label{SM with Polyak}

We begin this section by considering the classical projected subgradient method for solving the convex optimization problem \eqref{mainproblem-inner}.
The method is described as follows:
for a given initial point $\yv_1\in X_0$, compute
\begin{equation}\label{subgradient-method}
	\yv_{k+1}=P_{X_0}(\yv_k-\lambda_k h'(\yv_k))\quad\text{for all $k\geq1$},
\end{equation}
where $\{\lambda_k\}_{k\geq1}$ is a sequence of positive stepsizes. Unlike in gradient descent for smooth functions, a step along a subgradient direction is not guaranteed to decrease the objective value or to reduce the distance to an optimal solution $\uv\in X$. Consequently, the stepsize $\lambda_k$ must be chosen carefully to ensure that each update reduces the distance to $\uv$, i.e., $\|\yv_{k+1}-\uv\|<\|\yv_k-\uv\|$ for all $k\geq1$.
By using the properties of the metric projection, we obtain the following fundamental inequality for the projected subgradient method:
\begin{equation}\label{p}
    \|\yv_{k+1}-\uv\|^2\leq\|\yv_k-\uv\|^2-2\lambda_k(h(\yv_k)-h^*)+\lambda_k^2\|h'(\yv_k)\|^2
\end{equation}
for all $k\geq1$ and $\uv\in X$.
Recall Polyak's stepsize rule (see, e.g., \cite{P01}), given by
\begin{equation}\label{Polyak-stepsize}
  \displaystyle  \lambda_k:=
    \begin{cases}
       \displaystyle \frac{h(\yv_k)-h^*}{\|h'(\yv_k)\|^2} &\quad\text{if $h'(\yv_k)\neq\mathbf{0}$},\\
       \displaystyle \lambda\hspace{3mm} (\lambda>0) &\quad\text{if $h'(\yv_k)=\mathbf{0}$}
    \end{cases}
\end{equation}
for all $k\geq1$.
Combining this stepsize choice with the fundamental inequality \eqref{p} yields a strictly decreasing sequence of distances from $\{\yv_k\}_{k\geq1}$ to $\uv$, thereby establishing the convergence of the generated sequence to an optimal solution $\uv$.
Furthermore, if $h'(\yv_k)=\mathbf{0}$, then $\yv_k$ is an optimal solution of problem \eqref{mainproblem-inner}, and it follows from \eqref{subgradient-method} and \eqref{Polyak-stepsize} that $\yv_l=\yv_k$ for all $l\geq k$.

Motivated by these advantages, we adopt this rule to choose the stepsize $\{\beta_k\}_{k\geq1}$ associated with the inner-level objective in \nameref{algorithm1}, whose more complex structure makes its convergence more difficult to establish. To avoid a case distinction based on the value of $h'(\xv_k)$ in the proof, we introduce the following modified stepsize rule with a parameter $\eta>0$:
\begin{equation*}
   \displaystyle \beta_k:=
    \begin{cases}
       \displaystyle \frac{h(\xv_k)-h^*}{\|h'(\xv_k)\|^2} &\quad\text{if $\|h'(\xv_k)\|>\eta$},\\
       \displaystyle \frac{h(\xv_k)-h^*}{\eta^2} &\quad\text{if $\|h'(\xv_k)\|\leq\eta$}
    \end{cases}
\end{equation*}
for all $k\geq1$.
Since the constant $\eta$ can be any positive number and only scales the stepsize $\beta_k$, setting $\eta=1$ simplifies the rule to
\begin{equation}\label{beta}
    \beta_k:=\frac{h(\xv_k)-h^*}{(\max\{1,\|h'(\xv_k)\|\})^2}
\end{equation}
for all $k\geq1$. In addition, Proposition \ref{prop-bdd-G} guarantees the existence of a constant $C$ such that $\max\{1,\|h'(\xv_k)\|\}\leq C$ for all $k\geq1$.

\subsection{General convergence}\label{General Convergence}

To begin the convergence analysis of \nameref{algorithm1} under the stepsize rule \eqref{beta}, we analyze the behavior of the sequence of  objective values at both levels in the following theorem. The theorem also establishes the subsequential convergence of the generated sequence to a solution of problem \eqref{mainproblem} when the stepsize sequence $\{\alpha_k\}_{k\geq1}$ is diminishing.

\begin{theorem}\label{thm1-GC}
Let $\{\xv_k\}_{k\geq1}$ be a sequence generated by \nameref{algorithm1} with the stepsize sequence $\{\beta_k\}_{k\geq1}$ given by \eqref{beta}. The following statements hold:
\begin{itemize}
    \item[(i)] For all $N\geq1$, we have 
     \begin{align*}
         \left(h^N_{\mathrm{best}} - h^*\right)^2
        \leq \frac{2C^2}{{N}}\left({\mathrm{diam}^2(X_0)+ 2 m_u B\sum_{k=1}^N \alpha_k + 4 D^2 \sum_{k=1}^N\alpha_k^2}\right),
    \end{align*}
    and
    \begin{align*}
 \theta^N_{\mathrm{best}}-\theta^* \leq \frac{ \mathrm{diam}^2(X_0) + 4 D^2 \sum_{k=1}^N \alpha_k^2 }{2m_l  \sum_{k=1}^N \alpha_k}.  
    \end{align*}
    \item[(ii)] If $\sum_{k=1}^\infty\alpha_k=\infty$ and   $\sum_{k=1}^\infty\alpha_k^2<\infty$, 
then
$\liminf_{k\to\infty}\theta_k\leq\theta^* $
and there exists a subsequence of
the sequence $\{\xv_k\}_{k\geq1}$ that converges to a solution of problem \eqref{mainproblem}. 
\end{itemize}
\end{theorem}

\begin{proof} \textit{(i)} We first recall from \eqref{eq1} that
     \begin{align*}
       \norm{\xv_{k+1}-\zv}^2  \leq&
       \norm{\xv_k-\zv}^2 - \norm{\xv_k-\xv_{k+1}}^2 + 2\alpha_k\innerprod{f'(\xv_k)+\theta_kg'(\xv_k)}{\zv-\xv_k} \nonumber\\
       &+ 2\beta_k\innerprod{h'(\xv_k)}{\zv-\xv_k}\ + 2\alpha_k\innerprod{f'(\xv_k)+\theta_k g'(\xv_k)}{\xv_k-\xv_{k+1}}\nonumber\\
       &+ 2\beta_k\innerprod{h'(\xv_k)}{\xv_k-\xv_{k+1}},
     \end{align*}
     for all $k\geq1$ and $\zv\in\mathcal{Z}$. By using Young's inequality on the last two inner product terms in the above inequality, we have $$2\alpha_k\innerprod{f'(\xv_k)+\theta_kg'(\xv_k)}{\xv_k-\xv_{k+1}}\leq4\alpha_k^2(\|f'(\xv_k)\|+\theta_k\|g'(\xv_k)\|)^2+\frac{1}{4}\norm{\xv_k-\xv_{k+1}}^2,$$ 
     and 
     $$2\beta_k\innerprod{h'(\xv_k)}{\xv_k-\xv_{k+1}}\leq \frac{3}{2}\beta_k^2\|h'(\xv_k)\|^2+\frac{2}{3}\norm{\xv_k-\xv_{k+1}}^2,$$ for all $k\geq1$.
     Combining these relations with the subgradient inequality for $f,-g$ and $h$, the above inequality becomes
    \begin{align*}
         \norm{\xv_{k+1}-\zv}^2
         \leq& \norm{\xv_k-\zv}^2 -\frac{1}{12}\norm{\xv_k-\xv_{k+1}}^2 + 2 \alpha_k (f(\zv)-\theta_k g(\zv))
        +2\beta_k(h^*-h(\xv_k))\\
       &+ 4\alpha_k^2\norm{f'(\xv_k)+\theta_kg'(\xv_k)}^2 + \frac{3}{2} \beta_k^2\norm{h'(\xv_k)}^2,
    \end{align*}
    for all $k\geq1$ and $\zv\in\mathcal{Z}$.
    Plugging $ \beta_k:=\frac{h(\xv_k)-h^*}{(\max\{1,\|h{'}(\xv_{k})\|\})^2}$ into the above inequality and utilizing the boundedness from Proposition \ref{prop-bdd-G} leads to
     \begin{equation}\label{thm2-eq1}
        \norm{\xv_{k+1}-\zv}^2 \leq \norm{\xv_k-\zv}^2 -\frac{1}{12}\norm{\xv_k-\xv_{k+1}}^2 
        + 2\alpha_kg(\zv)\left(\theta^*-\theta_k \right)
        -\frac{(h(\xv_k)-h^*)^2}{2C^2}+ 4 D^2\alpha_k^2,
    \end{equation}
  for all $k\geq1$ and $\zv\in\mathcal{Z}$.
    By rearranging terms and summing this inequality from $k=1$ to $N$, we derive that
\begin{align*}
        \frac{1}{2C^2}\sum_{k=1}^N(h(\xv_k)-h^*)^2 \leq \norm{\xv_1-\zv}^2 + 2g(\zv)\sum_{k=1}^N\left|\theta_k-\theta^*\right|\alpha_k
        +4D^2\sum_{k=1}^N\alpha_k^2,
    \end{align*}
     for all $\zv\in\mathcal{Z}$. 
   It follows from the boundedness guaranteed in Proposition \ref{prop-bdd-G} that
    \begin{align*}
         \left(h^N_{\mathrm{best}} - h^*\right)^2
        \leq \frac{2C^2}{{N}}\left({\mathrm{diam}^2(X_0)+  2m_u B\sum_{k=1}^N \alpha_k + 4 D^2 \sum_{k=1}^N\alpha_k^2}\right).
    \end{align*}
    Similarly, from inequality \eqref{thm2-eq1}, we obtain
    \begin{align}\label{thm2-eq2}
        2g(\zv) \sum_{k=1}^N\alpha_k \left(\theta_k-\theta^*\right)\leq \norm{\xv_1-\zv}^2+ 4 D^2\sum_{k=1}^N\alpha_k^2,
    \end{align}
     for all $\zv\in\mathcal{Z}$,
which yields 
\begin{align*}
\theta^N_{\mathrm{best}}-\theta^* \leq \frac{ \mathrm{diam}^2(X_0) + 4 D^2 \sum_{k=1}^N \alpha_k^2 }{ 2m_l  \sum_{k=1}^N \alpha_k}.  
    \end{align*}
    \textit{(ii)} Assume that $\sum_{k=1}^\infty\alpha_k=\infty$ and   $\sum_{k=1}^\infty\alpha_k^2<\infty$. By taking the limit as $N\to\infty$ in \eqref{thm2-eq2}, we can ensure that 
$\liminf_{k\to\infty}\theta_k\leq\theta^*.$ 
To prove there that a subsequence of the generated sequence converges, we divide the proof into two cases according to the behavior of the sequences $\{\norm{\xv_k-\zv}^2\}_{k\geq1}$ for $\zv\in \mathcal{Z}$:\\
      \indent\textbf{Case 1:} Suppose that there exists $k_0\geq1$ such that the sequence $\{\norm{\xv_k-\zv}^2\}_{k\geq k_0}$ is nonincreasing for all $\zv\in \mathcal{Z}$. 
      Then $\lim_{k\to\infty}\norm{\xv_k-\zv}$ exists for all $\zv\in \mathcal{Z}$. Rearranging inequality  \eqref{thm2-eq1} and invoking the bound in Proposition \ref{prop-bdd-G} yields
      \begin{align*}
          \frac{(h(\xv_k)-h^*)^2}{2C^2} \leq \norm{\xv_{k}-\zv}^2 - \norm{\xv_{k+1}-\zv}^2 + 2m_uB\alpha_k + 4 D^2\alpha_k^2,
      \end{align*}
      for all $k\geq1$ and $\zv\in \mathcal{Z}$.
      Thus, we have $\lim_{k\to\infty}h(\xv_k)=h^*$. Since the sequence $\{\xv_k\}_{k\geq1}$ is bounded, 
      there exists a subsequence $\{\xv_{k_l}\}_{l\geq1}$ of $\{\xv_k\}_{k\geq1}$ such that $\lim_{l\to\infty} \theta_{k_l}=\liminf _{k\to\infty}\theta_{k}$ and $\lim_{l\to\infty}\xv_{k_l}=\hat{\xv}\in\R^n$.
    It follows that $\hat{\xv}\in X_0$ and 
    $h(\hat{\xv}) =\lim_{l\to\infty} h(\xv_{k_l})=h^*$, which implies that $\hat{\xv}\in X$. 
    Moreover, we have 
        $\frac{f(\hat{\xv})}{g(\hat{\xv})}=\lim_{l\to\infty}\theta_{k_l}
        \leq\theta^*.$ 
   Hence, $\hat{\xv}\in \mathcal{Z}$. 
    \\
   \indent\textbf{Case 2:} Assume that there exist a point $\zv\in\mathcal{Z}$ and a subsequence $\{\norm{\xv_{k_p}-\zv}^2\}_{p\geq1}$ of $\{\norm{\xv_k-\zv}^2\}_{k\geq1}$ such that $\norm{\xv_{k_p}-\zv}^2<\norm{\xv_{k_p+1}-\zv}^2$ for all $p\geq1$. Let $\{\tau(k)\}_{k\geq k_1}$  be defined as in Proposition \ref{prop_tau}.
   Then we obtain
   \begin{equation}\label{eq5}
        \norm{\xv_{\tau(k)}-\zv}^2<\norm{\xv_{\tau(k)+1}-\zv}^2\quad\text{and}\quad\norm{\xv_{k}-\zv}^2<\norm{\xv_{\tau(k)+1}-\zv}^2,
    \end{equation}
    for all $k\geq k_1$. Combining inequalities \eqref{thm2-eq1} and \eqref{eq5} leads to
    \begin{align*}
    \frac{(h(\xv_{\tau(k)})-h^*)^2}{2C^2} + \frac{1}{12}\norm{\xv_{\tau(k)}-\xv_{\tau(k)+1}}^2 
    \leq 2m_uB\alpha_{\tau(k)} + 4 D^2\alpha_{\tau(k)}^2,
      \end{align*}
     for all $k\geq k_1$.
      Thus 
      $\lim_{k\to\infty}h(\xv_{\tau(k)})=h^*$ and $\lim_{k\to\infty}\norm{\xv_{\tau(k)}-\xv_{\tau(k)+1}}=0$. Moreover, we have
      $2g(\zv) \left(\theta_{\tau(k)}-\theta^*\right) 
      \leq 4D^2\alpha_{\tau(k)},$
 for all $k\geq k_1$, which yields $\limsup_{k\to\infty}\theta_{\tau(k)}\leq \theta^*$.
 Next, since $\lim_{k\to\infty}\tau(k)=\infty$, we can select a subsequence $\{\xv_{\tau(k_l)}\}_{l\geq1}$ of $\{\xv_{\tau(k)}\}_{k\geq1}$ satisfying $\tau(k_1)<\tau(k_2)<\cdots$, which implies that $\{\xv_{\tau(k_l)}\}_{l\geq1}$ is also a subsequence of  $\{\xv_k\}_{k\geq1}$ and
$\limsup_{l\to\infty}\theta_{\tau(k_l)}\leq\limsup_{k\to\infty}\theta_{\tau(k)}.$ 
Since the sequence $\{\xv_{\tau(k_l)}\}_{l\geq1}$ is bounded, there exists a subsequence $\{\xv_{\tau({k_l}_j)}\}_{j\geq1}$ of $\{\xv_{\tau(k_l)}\}_{l\geq1}$ such that 
$\lim_{j\to\infty}\xv_{\tau({k_l}_j)}=\hat{\xv}\in\R^n$.
    Then $h(\hat{\xv})=\lim_{j\to\infty} h(\xv_{\tau({k_l}_j)})=h^*$. The closedness property of $X_0$ yields that $\hat{\xv}\in X_0$, and so $\hat{\xv}\in X$. 
    Moreover, we have
        $\frac{f(\hat{\xv})}{g(\hat{\xv})}=\lim_{j\to\infty}\theta_{\tau({k_l}_j)}
        \leq \theta^*,$
    and hence, $\hat{\xv}\in \mathcal{Z}$. 
    
    Consequently, in both cases, we obtain that there exists a subsequence of $\{\xv_{k}\}_{k\geq1}$ that converges to a point in $\mathcal{Z}$.
\end{proof}

Next, using Remark \ref{int_sum}, we derive the upper bound in Theorem \ref{thm1-GC}\textit{(i)} for two specific choices of the stepsize $\{\alpha_k\}_{k\geq1}$: the constant stepsize $\alpha_k:=\alpha_0$ and the diminishing stepsize $\alpha_k:=\frac{\alpha_0}{k^a}$, where $\alpha_0>0$ and $a\in(0.5,1)$.

\begin{corollary}\label{cor1-GC}
Let $\{\xv_k\}_{k\geq1}$ be a sequence generated by \nameref{algorithm1} with the stepsize $\{\beta_k\}_{k\geq1}$ given by \eqref{beta}, and let $\alpha_0>0$ and $a\in(0.5,1)$. Then the following statements hold:
    \begin{itemize}
    \item[(i)] If $\alpha_k:=\alpha_0$ for all $k\geq1$, then the following inequalities hold for all $N\geq1$:
    \begin{align*}
       h^N_{\mathrm{best}} - h^*
        \leq\sqrt{2C^2\left(\frac{\mathrm{diam}^2(X_0)}{N}+ 2 \alpha_0 m_u B + 4 \alpha_0^2 D^2 \right)} ,
    \end{align*}
    and
     \begin{align*}
\theta^N_{\mathrm{best}}-\theta^* \leq \frac{ \mathrm{diam}^2(X_0) }{2 \alpha_0 m_l  N}+ \frac{2\alpha_0 D^2}{m_l}.  
    \end{align*}
        \item[(ii)] If $\alpha_k:=\frac{\alpha_0}{k^a}$ for all $k\geq1$, then the following inequalities hold for all $N\geq1$:
        \begin{align*}
     h^N_{\mathrm{best}} - h^*\leq \sqrt{\left({A_1+ \frac{2 \alpha_0m_u B}{1-a}}\right)\frac{2C^2}{N^a}} 
\end{align*}
and
\begin{align*}
       \theta^N_{\mathrm{best}}-\theta^* \leq\displaystyle \frac{ (1-a)A_1 }{2\alpha_0 m_l  \left(\left(\frac{2}{3}\right)^{1-a}-\left(\frac{1}{3}\right)^{1-a}\right)(N+2)^{1-a}}
\end{align*}
where $A_1:=\mathrm{diam}^2(X_0) + 4 D^2 \sum_{k=1}^\infty\alpha_k^2$. 
    \end{itemize}
\end{corollary}

\begin{proof}
     First, choosing the constant stepsize $\alpha_k:=\alpha_0$ for all $k\geq1$ in Theorem \ref{thm1-GC}\textit{(i)} yields
    \begin{align*}
        h^N_{\mathrm{best}} - h^*
        \leq \sqrt{2C^2\left(\frac{\mathrm{diam}^2(X_0)}{N}+  2\alpha_0 m_u B + 4 \alpha_0^2 D^2 \right)} ,
    \end{align*}
    and
     \begin{align*}
 \theta^N_{\mathrm{best}}-\theta^* \leq \frac{ \mathrm{diam}^2(X_0) }{ 2\alpha_0 m_l  N}+ \frac{2\alpha_0 D^2}{m_l}.  
    \end{align*}
Next, we set the diminishing stepsize $\alpha_k:=\frac{\alpha_0}{k^a}$ for all $k\geq1$ and apply the results in Remark \ref{int_sum}, we obtain the following results.
For $a\in(0.5,1)$, we have
     \begin{align*}
        \left(h^N_{\mathrm{best}} - h^*\right)^2
        \leq \frac{2C^2}{{N}}\left({A_1+ \frac{2 \alpha_0m_u B}{1-a}}N^{1-a}\right)
        \leq \left({A_1+ \frac{2 \alpha_0m_u B}{1-a}}\right)\frac{2C^2}{N^a},
    \end{align*}
    and
    \begin{align*}
\theta^N_{\text{best}}-\theta^* 
\leq \frac{ (1-a)A_1 }{2\alpha_0 m_l  \left(\left(\frac{2}{3}\right)^{1-a}-\left(\frac{1}{3}\right)^{1-a}\right)}\cdot\frac{1}{(N+2)^{1-a}}.  
\end{align*}
\end{proof}

Corollary \ref{cor1-GC}\textit{(i)} shows that, for a constant stepsize $\alpha_0$,  
$$N\geq\max\left\{\frac{\mathrm{diam}^2(X_0)}{(\epsilon_h^2/2C^2)-2\alpha_0m_uB-4\alpha_0^2D^2},\frac{\mathrm{diam}^2(X_0)}{2\alpha_0m_l\epsilon_{f/g}-4\alpha_0^2D^2}\right\}$$ iterations suffice to ensure that $h^N_{\mathrm{best}} - h^*\leq \epsilon_h$ and $\theta^N_{\mathrm{best}}-\theta^*\leq\epsilon_{f/g}$. Moreover, under the diminishing stepsize $\alpha_k:=\frac{\alpha_0}{k^a}$ for all $k\geq1$ which is satisfying the condition in Theorem \ref{thm1-GC}\textit{(ii)}, the inner-level convergence rate is $\mathcal{O}\left(\frac{1}{\sqrt{N^{a}}}\right)$ 
and the outer-level objective gap is bounded above by $\mathcal{O}\left(\frac{1}{N^{1-a}}\right)$, where $a\in(0.5,1)$. 
Since the nonnegativity of $\theta_k-\theta^*$ is not guaranteed for all $k\geq1$, the analysis provides only an upper bound on the outer-level gap rather than a convergence rate.
Furthermore, the convergence of the whole sequence $\{\xv_k\}_{k\geq1}$ has not been established in this case.

\subsection{Convergence under weak sharp minima}\label{under Weak Sharp Minima}

Beyond the primary convergence behavior established above, the convergence result for \nameref{algorithm1} under the stepsize rule \eqref{beta}, presented in Theorem \ref{thm1-GC}, can be improved under an additional assumption.

\vskip0.2cm

In this section, we introduce the weak sharp property of the inner-level problem \eqref{mainproblem-inner}, which requires the inner-level objective gap to grow at least linearly with the distance to its solution set.  

\begin{assumption}\label{assumption-dist} 
   The solution set $X$ is a set of weak sharp minima of $h$ over $X_0$, that is, there exists $\gamma>0$ such that
    \begin{equation*}
        \dist{(\xv,X)}\leq \gamma(h(\xv)-h^*)\quad\text{for all } \xv\in X_0.
    \end{equation*}
\end{assumption}

This property was introduced by Burke and Ferris \cite{BF93} and further developed by Burke and Deng \cite{BD02, BD05}.
It is particularly useful in simple bilevel optimization \cite{CJHM24, EQY25, SBY24}, since it allows the distance to the inner-level solution set to be bounded by the inner-level optimality gap. This, in turn, relates the outer-level objective value at an iterate to its values at points in that set.

\vskip0.2cm

The following example shows that Assumption \ref{assumption-dist} holds in a practical setting.

\begin{example}
 Let $A\in\mathbb{R}^{p\times n}$, $\bv\in\mathbb{R}^p$, and $c,d\in\mathbb{R}$ with $c<d$. Consider the problem
 \begin{equation*}		
 \begin{array}{ll}
\mathrm{minimize}\hskip0.2cm\indent  \displaystyle \|A\xv-\bv\|_1\\
\mathrm{subject \hskip0.2cm to}\indent \displaystyle  \xv\in [c,d]^n.
\end{array}
\end{equation*} 
 For every $\vv\in\mathbb{R}^p$ and $\sv\in\{-1,1\}^p$, we have
$\sv^\top \vv\le\sum_{i=1}^p|\vv_i|=\|\vv\|_1$, with equality if $\sv_i=\mathrm{sign}(\vv_i)$
(and $\sv_i=1$ if $\vv_i=0$). Hence,
$\|A\xv-\bv\|_1=\max_{\sv\in\{-1,1\}^p}\big\{\langle A^\top \sv,\xv\rangle-\sv^\top \bv\big\}$, which is the maximum of finitely many affine functions of $\xv$.
Moreover, $[c,d]^n=\{\xv:\ \xv_i\le d,\ -\xv_i\le -c,\ i=1,\dots,n\}$ is a polyhedron described by $2n$ linear inequalities.
Thus, the function $\|A\xv-\bv\|_1+\iota_{[c,d]^n}(\xv)$ is a proper polyhedral convex function on $[c,d]^n$, where $\iota_{[c,d]^n}$ is the indicator function of $[c,d]^n$, that is, $\iota_C(\xv)=0$ if $\xv\in C$ and $+\infty$ otherwise. 
Since $[c,d]^n$ is compact and $\|A\xv-b\|_1$ is continuous, the solution set of this problem is nonempty, and it follows from \cite[Corollary 3.6]{BF93} that this solution set is a set of weak sharp minima of $\|A\xv-b\|_1$ over $[c,d]^n$.
\end{example}

Hence, under the weak sharp minima property of the inner-level problem (Assumption \ref{assumption-dist}), we can verify the existence of a lower bound for $\theta_k-\theta^*$ for all $k\geq1$. Using this fact, we establish the following descent-type inequality. 

\begin{lemma}\label{Lemma1-LC}
Let $\{\xv_k\}_{k\geq1}$ be a sequence generated by \nameref{algorithm1} with the stepsize $\{\beta_k\}_{k\geq1}$ given by \eqref{beta}. Assume that Assumption \ref{assumption-dist} holds true.
Then, for all $k\geq1$ and $\zv\in\mathcal{Z}$, we have
        \begin{align*}
        \|\xv_{k+1}-\zv\|^2
\leq \|\xv_k-\zv\|^2-\frac{(h(\xv_k)-h^*)^2}{4C^2}
+\Gamma\alpha_k^2,
    \end{align*}
    where $\Gamma:=4 D^2+\frac{4\gamma^2m_u^2C^2D^2}{m_l^2}$.
\end{lemma}

\begin{proof}  Let $k\geq1$ and $\zv\in\mathcal{Z}$ be given. 
By adding and subtracting $\frac{f(P_X(\xv_k))}{g(P_X(\xv_k))}$ and $\frac{f(P_X(\xv_k))}{g(\xv_k)}$, and then using the subgradient inequalities  for the convex functions $f$ and $-g$, we obtain
 \begin{align*}
        \theta^*-\theta_k 
        = &\hspace{1mm} \theta^* - \frac{f(P_X(\xv_k))}{g(P_X(\xv_k))} + \frac{f(P_X(\xv_k))}{g(P_X(\xv_k))g(\xv_k)}\left(g(\xv_k)-g(P_X(\xv_k))\right)\\
        &+ \frac{1}{g(\xv_k)}\left(f(P_X(\xv_k)) - f(\xv_k)\right)\nonumber\\
        \leq &\hspace{1mm} \theta^* - \frac{f(P_X(\xv_k))}{g(P_X(\xv_k))} + \frac{f(P_X(\xv_k))}{g(P_X(\xv_k))g(\xv_k)}\innerprod{g{'}(P_X(\xv_k))}{P_X(\xv_k)-\xv_k}\nonumber\\
        &+\frac{1}{g(\xv_k)}\innerprod{f{'}(P_X(\xv_k))}{P_X(\xv_k)-\xv_k}\nonumber\\
         \leq &\hspace{1mm} \theta^* - \frac{f(P_X(\xv_k))}{g(P_X(\xv_k))}\\
         &+\frac{1}{g(\xv_k)}\left(\norm{f{'}(P_X(\xv_k))}+\frac{f(P_X(\xv_k))}{g(P_X(\xv_k))}\norm{g{'}(P_X(\xv_k))}\right)\norm{P_X(\xv_k)-\xv_k}\nonumber\\
         \leq &\hspace{1mm} \theta^* - \frac{f(P_X(\xv_k))}{g(P_X(\xv_k))}+\frac{D}{m_l}\dist(\xv_k,X),
    \end{align*}
    where $D$ is given in Proposition \ref{prop-bdd-G}.
    Consequently, neglecting the nonpositive term $\theta^* - \frac{f(P_X(\xv_k))}{g(P_X(\xv_k))}$ and applying Assumption \ref{assumption-dist} leads to
    \begin{align*}
        \theta^*-\theta_k \leq \frac{\gamma D}{m_l} (h(\xv_k)-h^*),
    \end{align*}
which implies that the statement of inequality \eqref{thm2-eq1} becomes
    \begin{align*}
        \norm{\xv_{k+1}-\zv}^2
       \leq& \norm{\xv_k-\zv}^2 
        +\frac{2\gamma m_uD\alpha_k}{m_l}(h(\xv_k)-h^*)
         -\frac{(h(\xv_k)-h^*)^2}{2C^2}+ 4 D^2\alpha_k^2\nonumber\\
\leq& \norm{\xv_k-\zv}^2-\frac{(h(\xv_k)-h^*)^2}{4C^2}
+\Gamma\alpha_k^2,
    \end{align*}
    where the last inequality follows from  Young's inequality applied to the second term.
    \end{proof}

   By applying Lemma \ref{Lemma1-LC} in place of inequality \eqref{thm2-eq1} and following arguments similar to those in proofs of Theorem \ref{thm1-GC}\textit{(i)} and Corollary \ref{cor1-GC}, we obtain refined convergence results for the inner-level objective values, as stated in the following theorem.

    \begin{theorem}\label{Thm1-LC}
     Let $\{\xv_k\}_{k\geq1}$ be a sequence generated by \nameref{algorithm1} with the stepsize $\{\beta_k\}_{k\geq1}$ given by \eqref{beta}, and let $\alpha_0>0$ and $a\in(0.5,1)$. Suppose that  Assumption \ref{assumption-dist} holds. Then the following statements hold:
    \begin{itemize}
    \item[(i)] For all $N\in\mathbb{N}$, we have  \begin{align*}
        h^N_{\mathrm{best}} - h^*
        \leq 2C\sqrt{\frac{\mathrm{diam}^2(X_0)+ \Gamma \sum_{k=1}^N\alpha_k^2}{N}}.
    \end{align*} 
    \item[(ii)] If $\alpha_k:=\alpha_0$ for all $k\geq1$, then the following inequalities hold for all $N\geq1$:
    \begin{align*}
       h^N_{\mathrm{best}} - h^*
        \leq2C\sqrt{\left(\frac{\mathrm{diam}^2(X_0)}{N}+  \alpha_0^2 \Gamma \right)}.
    \end{align*}  
        \item[(iii)] If $\alpha_k:=\frac{\alpha_0}{k^a}$ for all $k\geq1$, then the following inequalities hold for all $N\geq1$:
        \begin{align*}
   h^N_{\mathrm{best}} - h^*\leq 2C\sqrt{\frac{A_2}{N}},
\end{align*}
where  $A_2:=\mathrm{diam}^2(X_0) + \Gamma \sum_{k=1}^\infty\alpha_k^2$.
    \end{itemize}
\end{theorem}

Under Assumption \ref{assumption-dist}, we not only obtain an improved rate of convergence for the inner-level problem as shown in Theorem \ref{Thm1-LC}, but also ensure the convergence of the whole sequence $\{\xv_k\}_{k\geq1}$ to an optimal solution of problem \eqref{mainproblem}, as stated in the following theorem.

    \begin{theorem}\label{thm2_LC}
Let $\{\xv_k\}_{k\geq1}$ be a sequence generated by \nameref{algorithm1} with the stepsize $\{\beta_k\}_{k\geq1}$ given by \eqref{beta}. Suppose that Assumption \ref{assumption-dist} holds and that the stepsize $\{\alpha_k\}_{k\geq1}$ satisfies
 $\sum_{k=1}^\infty \alpha_k=\infty$ and $\sum_{k=1}^\infty \alpha_k^2<\infty$.
 Then, the whole sequence $\{\xv_k\}_{k\geq1}$ converges to a point in $\mathcal{Z}$.
\end{theorem}
\begin{proof}
 It follows from Theorem \ref{thm1-GC} that $\liminf_{k\to\infty}\theta_k\leq\theta^* $.
     Moreover, Lemma \ref{Lemma1-LC} and Propositon \ref{prop_lim} ensure that $\lim_{k\to\infty} h(\xv_k)=h^*$ and that $\lim_{k\to\infty}\norm{\xv_k-\zv}$ exists for all $\zv\in\mathcal{Z}$.
    Since the sequence $\{\xv_k\}_{k\geq1}$ is bounded, 
    there exists a subsequence $\{\xv_{k_l}\}_{l\geq1}$ of $\{\xv_k\}_{k\geq1}$ such that $\lim_{l\to\infty} \theta_{k_l}=\liminf _{k\to\infty}\theta_k$ and $\lim_{l\to\infty}\xv_{k_l}=\hat{\xv}\in\R^n$.
    It follows that $\hat{\xv}\in X_0$ 
   and $h(\hat{\xv})=\lim_{l\to\infty} h(\xv_{k_l})=h^*$, which yields that $\hat{\xv}\in X$. 
    Furthermore, we have
        $\frac{f(\hat{\xv})}{g(\hat{\xv})}=\lim_{l\to\infty}\theta_{k_l}
        \leq\theta^*,$
    and hence $\hat{\xv}\in \mathcal{Z}$. 
    Consequently, the sequences $\{\xv_k\}_{k\geq1}$ 
    converge to $\hat{\xv}\in \mathcal{Z}$. This completes the proof.
\end{proof}

\subsection{Convergence under strong convexity}\label{under Strong Convexity}

Alternatively, replacing Assumption~\ref{assumption-dist} with  $\mu_f$-strong convexity of the outer-level numerator function $f$, for some $\mu_f>0$, we can improve the convergence behavior of \nameref{algorithm1}.
 Since $f$ is $\mu_f-$strongly convex and nonnegative on $X_0$, and $g$ is concave, positive, and bounded above by $m_u$ on $X_0$, it follows that $f/g$ is strongly quasiconvex\footnote{A function $\phi$ is said to be \emph{strongly quasiconvex} with modulus $\kappa>0$ on a convex set $K$ if
$\phi(\lambda x+(1-\lambda)y)\le\max\{\phi(x),\phi(y)\}-\kappa\lambda(1-\lambda)\|x-y\|^2$,
for all $x,y\in K,\ \lambda\in[0,1]$. 
} on $X_0$ with modulus $\mu_f/m_u$ 
(see \cite[Proposition 4.1]{ILMY24} and \cite[Proposition 9]{GLM25}). Consequently, problem \eqref{mainproblem} admits a unique solution (see \cite[Theorem 21]{GLM25}).
In addition, we will prove that, under this strong convexity, we can improve
the inner-level convergence rate to $\mathcal{O}\left(\frac{1}{\sqrt{N}}\right)$ and the outer-level bound to $\mathcal{O}\left(\frac{1}{N}\right)$.
Furthermore, if Assumption \ref{assumption-dist} also holds, the inner-level convergence rate improves to  $\mathcal{O}\left(\frac{1}{N}\right)$. 

\begin{theorem}\label{thm_SC_convergence}
    Let $\{\xv_k\}_{k\geq1}$ be a sequence generated by \nameref{algorithm1} with the stepsize $\{\beta_k\}_{k\geq1}$ given by \eqref{beta}. Suppose further that $f$ is a $\mu_f$-strongly convex function 
    and that the stepsize $\{\alpha_k\}_{k\geq1}$ is given by $\alpha_k:=\frac{3}{\mu_f(k+2)}$ for all $k\geq1$. Then the following statements hold:
\begin{itemize}
    \item [(i)] For all $N\geq1$, we have
 \begin{equation*}
    h^N_{\mathrm{best}}-h^* \leq \sqrt{6m_u\mu_f{B}+36D^2}\cdot\frac{C}{\mu_f\sqrt{2N+3}},
\end{equation*}
and
    \begin{equation*}
    \theta^N_{\mathrm{best}}-\theta^*\leq \frac{18D^2}{m_l\mu_f (2N+3)}.
\end{equation*}
     \item[(ii)] Suppose Assumption \ref{assumption-dist} holds. Then, for all  $N\geq1$, we have     
     \begin{equation*}
    h^N_{\mathrm{best}}-h^* \leq \frac{2C\sqrt{3\Gamma}}{\mu_f(N+1)},
    \end{equation*}  
      where $\Gamma:=4 D^2+\frac{4\gamma^2m_u^2C^2D^2}{m_l^2}$.
\end{itemize}
\end{theorem}

\begin{proof} \textit{(i)} Let $\zv^*$ be the unique solution of problem \eqref{mainproblem}. 
      Using a similar proof technique as in  inequality \eqref{thm2-eq2} along with the strong convexity of the function \(f\), we derive that
    \begin{align}\label{eq8}
    \norm{\xv_{k+1}-\zv^*}^2 
    \leq
   (1-\mu_f\alpha_k) \norm{\xv_k-\zv^*}^2 + 2\alpha_k\left(f(\zv^*)-\theta_k g(\zv^*)\right)-\frac{(h(\xv_k)-h^*)^2}{2C^2}+ 4 D^2\alpha_k^2,
\end{align}  
for all $k\geq1$. 
Using the bounds in Proposition \ref{prop-bdd-G}, we have $f(\zv^*)-\theta_k g(\zv^*)\leq g(\zv^*)\left|\theta_k-\theta^*\right|\leq m_uB$, and hence the inequality \eqref{eq8} becomes
\begin{align*}
     \norm{\xv_{k+1}-\zv^*}^2 
   \leq
   (1-\mu_f\alpha_k) \norm{\xv_k-\zv^*}^2 + 2\alpha_km_uB-\frac{(h(\xv_k)-h^*)^2}{2C^2}+ 4 D^2\alpha_k^2.
\end{align*}
Next, substituting $\alpha_k=\frac{3}{\mu_f(k+2)}$ into the above inequality and multiplying both sides by $k(k+1)$, we have
\begin{align*}
    \frac{k(k+1)(h(\xv_k)-h^*)^2}{2C^2} 
    \leq& \left(\frac{k-1}{k+2}\right) k(k+1)\norm{\xv_k-\zv^*}^2 -k(k+1)\norm{\xv_{k+1}-\zv^*}^2 \\
    & + \frac{6m_uBk(k+1)}{\mu_f(k+2)}+ \frac{36D^2k(k+1)}{\mu_f^2(k+2)^2}\\
\leq& (k-1)k\norm{\xv_k-\zv^*}^2-k(k+1)\norm{\xv_{k+1}-\zv^*}^2+\frac{(6m_u\mu_f{B}+36D^2)k}{\mu_f^2},
\end{align*}
for all $k\geq1$. Consequently, summing the above inequality over $k$ from $1$ to $N$, we obtain
\begin{align*}
    \left(h^N_{\text{best}}-h^*\right)^2 \leq \frac{12C^2(m_u\mu_f{B}+6D^2)\sum_{k=1}^N k}{\mu_f^2\sum_{k=1}^N k^2},
\end{align*}
which, together with the formulas for the sums $\sum_{k=1}^N k=\frac{N(N+1)}{2}$ and $\sum_{k=1}^N k^2=\frac{N(N+1)(2N+1)}{6}$, leads to
\begin{equation*}
    h^N_{\mathrm{best}}
    -h^* \leq \sqrt{m_u\mu_f{B}+6D^2}\cdot\frac{6C}{\mu_f\sqrt{2N+3}}.
\end{equation*}
In addition, rearranging inequality \eqref{eq8} and multiplying both sides by $\frac{k(k+1)}{\alpha_k}$ with $\alpha_k:=\frac{3}{\mu_f(k+2)}$, we obtain
 \begin{align*}
    k(k+1)\left(\theta_k-\theta^*\right) \leq&\frac{1}{2g(\zv^*)}\Big[\frac{\mu_f(k-1)k(k+1)}{3}\norm{\xv_k-\zv^*}^2\\
    &-\frac{\mu_fk(k+1)(k+2)}{3}\norm{\xv_{k+1}-\zv^*}^2+\frac{12D^2k}{\mu_f}\Big].
\end{align*}
Summing the above inequality over $k$ from $1$ to $N$ and using the same formulas for the sums as above, we obtain
\begin{align*}
    \theta^N_{\mathrm{best}}-\theta^* 
    \leq \frac{6D^2\sum_{k=1}^N k}{m_l\mu_f \sum_{k=1}^N k^2}
\end{align*}
which implies that
\begin{align*}
    \theta^N_{\mathrm{best}}-\theta^* 
    \leq \frac{18D^2}{m_l\mu_f (2N+3)}.
\end{align*}
\textit{(ii)} As in the proof of Lemma \ref{Lemma1-LC}, inequality \eqref{eq8} reduces to
     \begin{align*}
        \norm{\xv_{k+1}-\zv^*}^2
\leq (1-\mu_f\alpha_k)\norm{\xv_k-\zv^*}^2-\frac{(h(\xv_k)-h^*)^2}{4C^2}
+\Gamma\alpha_k^2.
    \end{align*}
     As before, substituting $\alpha_k:=\frac{3}{\mu_f(k+2)}$ into the above inequality and multiplying both sides by $k(k+1)$, we derive
    \begin{align*}
    \frac{k(k+1)(h(\xv_k)-h^*)^2}{4C^2} 
    \leq (k-1)k \norm{\xv_k-\zv^*}^2 -k(k+1)\norm{\xv_{k+1}-\zv^*}^2 + \frac{\Gamma}{\mu_f^2},
\end{align*}
Finally, 
summing the above inequality over $k$ from $1$ to $N$, we obtain
\begin{equation*}
    h^N_{\mathrm{best}}-h^* \leq \frac{2C\sqrt{3\Gamma}}{\mu_f(N+1)}.
\end{equation*} 
\end{proof}

The following theorem establishes the convergence of the generated sequence $\{\xv_k\}_{k\geq1}$	
to the unique solution of problem \eqref{mainproblem}.

\begin{theorem}\label{thm1-SC}
     Let $\{\xv_k\}_{k\geq1}$ be a sequence generated by \nameref{algorithm1} with the stepsize $\{\beta_k\}_{k\geq1}$ given by \eqref{beta}. 
     Suppose that  the stepsize $\{\alpha_k\}_{k\geq1}$ satisfies $\sum_{k=1}^\infty\alpha_k=\infty$ and   $\sum_{k=1}^\infty\alpha_k^2<\infty$. Suppose further that $f$ is a $\mu_f$-strongly convex function, and let $\zv^*$ be the unique solution of problem \eqref{mainproblem}. Then the sequence $\{\xv_k\}_{k\geq1}$ converges to $\zv^*$. 
\end{theorem}
\begin{proof}
    The proof is similar to that of Theorem~\ref{thm1-GC}\textit{(ii)}, with some additional details.
    Following the same arguments as in \textbf{Case 1}, we see that there exists a
subsequence of $\{\xv_k\}_{k\geq1}$ that converges to a point in $\mathcal{Z}$. Hence,
the convergence of the sequence $\{\xv_k\}_{k\geq1}$ to the point $\zv^*$ can be ensured. Similarly, following the same arguments as in \textbf{Case 2}, we can ensure that the sequence $\{\xv_{\tau({k_l}_j)}\}_{j\geq1}$ converges to the point $\zv^*$. When another subsequence $\{\xv_{\tau({k_l}_m)}\}_{m\geq1}$ of $\{\xv_{\tau({k_l})}\}_{l\geq1}$ has been chosen, a discussion similar to the one shows the convergence of the sequence $\{\xv_{\tau({k_l}_j)}\}_{j\geq1}$ with the same $\zv^*$. It follows that the sequence $\{\xv_{\tau({k_l})}\}_{l\geq1}$ converges to $\zv^*$. Since $\{\xv_{\tau({k_l})}\}_{l\geq1}$ is an arbitrary subsequence of $\{\xv_{\tau({k})}\}_{k\geq k_1}$, we ensure that $\lim_{k\to\infty}\norm{\xv_{\tau({k})}-\zv^*}=0$. According to  inequality \eqref{eq5} and the fact that $\lim_{k\to\infty}\norm{\xv_{\tau(k)}-\xv_{\tau(k)+1}}=0$, we guarantee that the sequence $\{\xv_k\}_{k\geq1}$ converges to $\zv^*$.
\end{proof}

\section{Convergence without boundedness of $X_0$}\label{without Boundedness}

The convergence analysis of \nameref{algorithm1} presented in Section \ref{SM with Polyak} relies on the boundedness of both the generated sequence and the subdifferentials of the objective functions, which is established in Proposition \ref{prop-bdd-G} under the assumption that the constraint set $X_0$
is bounded. For simplicity of notation, given the sequence $\{\xv_k\}_{k\geq1}$ generated by \nameref{algorithm1}, we denote
\begin{equation*}
    \dv_k:=f{'}(\xv_k)+\theta_kg{'}(\xv_k)\quad\text{for all $k\geq1$},
\end{equation*}
where $f{'}(\xv_k)\in\partial f(\xv_k)$ and $g{'}(\xv_k)\in \partial(-g)(\xv_k)$.
To ensure the boundedness of $\{\dv_k\}_{k\geq1}$ without requiring additional assumptions,
we restrict the search direction
$\dv_k$ to the closed unit ball centered at the origin by replacing it with
$\frac{{\dv_k}}{\max\left\{1,\norm{\dv_k}\right\}}$, rather than using the normalization
$\frac{\dv_k}{\norm{\dv_k}}$, 
which is undefined when $\dv_k=\mathbf{0}$.
Accordingly, the stepsize sequence $\{\alpha_k\}_{k\geq1}$ in \nameref{algorithm1} is replaced by
\begin{align}\label{alpha}
    \alpha_k:=\frac{\sigma_k}{\max\{1,\norm{\dv_k}\}},
\end{align}
where $\sigma_k>0$ for all $k\geq1$.
Nevertheless, additional assumptions are still required to guarantee the boundedness of the generated sequence. To this end, we analyze problem \eqref{mainproblem} under the following assumptions. 

\begin{assumption} Throughout this section, we assume that
    \begin{itemize} 
    \item[(A1${'}$)]  
    $X_0\subset\R^n$ is a nonempty, closed, and convex set , with a metric projection $P_{X_0}(x)$ that is explicitly computable for all $\xv\in\mathbb{R}^n$.  
   \item[(A2${'}$)]  
   $f:\R^n\to\R$ is a $\mu_f$-strongly convex function and $f(\xv)\geq0$ for all $\xv\in X_0$.
    \item[(A3${'}$)]  
    $g:\R^n\to\R$ is a concave function and there exist $m_u,m_l>0$ such that $m_l\leq g(\xv)\leq m_u$ for all $\xv\in X_0$.
    \item[(A4${'}$)]  
    $h:\R^n\to\R$ is a convex function.
    \item[(A5${'}$)] The solution set $X$ of problem \eqref{mainproblem-inner} is nonempty.
\end{itemize}  
\end{assumption}

Under the above assumptions, following an argument similar to that in Section \ref{under Strong Convexity}, we have that problem \eqref{mainproblem} admits the unique solution, which we denote by $\zv^*$.
The next lemma states important properties that will be used to prove the convergence of \nameref{algorithm1} with the stepsize rule \eqref{beta} and the modified stepsize \eqref{alpha}. We start with derive the estimate relating to the sequence $\{\norm{\xv_k-\zv^*}^2\}_{k\geq1}$, and subsequently ensure the boundedness of the generated sequence $\{\xv_k\}_{k\geq1}$.  

\begin{lemma}\label{lemma1-MSM}
Let $\{\xv_k\}_{k\geq1}$ be a sequence generated by \nameref{algorithm1} with the stepsize $\{\beta_k\}_{k\geq1}$ given by \eqref{beta} and the stepsize $\{\alpha_k\}_{k\geq1}$ given by $\alpha_k:=\frac{\sigma_k}{\max\{1,\norm{\dv_k}\}}$ for all $k\geq1$, where $\{\sigma_k\}_{k\geq1}$ is a sequence of positive real numbers. If $\sum_{k=1}^\infty \sigma_k^2<\infty$, then the sequence $\{\xv_k\}_{k\geq1}$ is bounded.
\end{lemma}

\begin{proof} 
 Applying the subgradient inequality to $h$ and Young's inequality to the last two inner-product terms in inequality \eqref{eq1}, and using the definitions of $\alpha_k$ and $\beta_k$, we obtain
    \begin{align}
        \norm{\xv_{k+1}-\zv^*}^2
       \leq& \norm{\xv_k-\zv^*}^2 - \frac{1}{12}\norm{\xv_k-\xv_{k+1}}^2 +\frac{2\sigma_k}{\max\{1,\norm{\dv_k}\}}\innerprod{\dv_k}{\zv^*-\xv_k}\nonumber\\
       &-\frac{(h(\xv_k)-h^*)^2}{2(\max\{1,\|h{'}(\xv_{k})\|\})^2}+4\sigma_k^2\label{eq10}
     \end{align}
     for all $k\geq1$.
    Now, we set $\varphi_1:=\norm{\xv_1-\zv^*}^2$ and 
       $ \varphi_k:=\norm{\xv_k-\zv^*}^2-4\sum_{j=1}^{k-1}\sigma_j^2 \hspace{2mm}\text{for all $k\geq2$.}$
   The inequality \eqref{eq10} can be written as
    \begin{equation}\label{eq1.2-MSM}
        \varphi_{k+1}-\varphi_k+\frac{2\sigma_k}{\max\{1,\norm{\dv_k}\}}\innerprod{\dv_k}{\xv_k-\zv^*}\leq0,
    \end{equation}
   for all $k\geq1$. To prove the boundedness of the generated sequence, we divide the proof into two cases according to the behavior of the sequence $\{\varphi_k\}_{k\geq1}$:\\
    \indent\textbf{Case 1:} Suppose that there exists  $k_0\geq1$ such that $\varphi_{k+1}\leq\varphi_k$ for all $k\geq k_0$. It follows that
    \begin{equation*}
        \norm{\xv_k-\zv^*}^2\leq \varphi_{k_1}+\sum_{j=1}^{k-1}\sigma_j^2,
    \end{equation*}
   for all $k\geq k_0$. By the assumption on $\{\sigma_k\}_{k\geq1}$, the sequence $\{\norm{\xv_k-\zv^*}^2\}_{k\geq1}$ is bounded, and hence so is $\{\xv_k\}_{k\geq1}$.\\
    \indent\textbf{Case 2:} Assume that there exists a subsequence $\{\varphi_{k_p}\}_{p\geq1}$ of $\{\varphi_k\}_{k\geq1}$ such that $\varphi_{k_p}<\varphi_{k_p+1}$ for all $p\geq1$.  Applying Proposition \ref{prop_tau}, we have
    \begin{equation}\label{eq1.3-MSM}
        \varphi_{\tau(k)}<\varphi_{\tau(k)+1}\quad\text{and}\quad\varphi_{k}<\varphi_{\tau(k)+1} \quad\text{for all $k\geq k_1$.}
    \end{equation}
Using relations \eqref{eq1.2-MSM} and \eqref{eq1.3-MSM},  and
    the  subgradient inequality for the convex
     functions $f$ and $-g$, we obtain
    \begin{align*}
0\leq\innerprod{\dv_{\tau(k)}}{\zv^*-\xv_{\tau(k)}}
\leq f(\zv^*)-\theta_{\tau(k)}g(\zv^*),
    \end{align*}
    which implies $\theta_{\tau(k)}\leq\theta^*$.
    
    In addition, applying the monotonicity of the subgradients of the $\mu_f$-strong monotonicity of $\partial f$ and  the monotonicity of  $\partial(-g)$, together with the fact that $\innerprod{\dv_{\tau(k)}}{\xv_{\tau(k)}-\zv^*}\leq0$, we obtain
    \begin{align*}
        \mu_f\norm{\xv_{\tau(k)}-\zv^*}^2 
        \leq& -\innerprod{f{'}(\zv^*)+\theta_{\tau(k)}g{'}(\zv^*)}{\xv_{\tau(k)}-\zv^*}\\
        \leq& \left(\norm{f{'}(\zv^*)}+\theta_{\tau(k)}\norm{g{'}(\zv^*)}\right)\norm{\xv_{\tau(k)}-\zv^*},
    \end{align*}
   where the last inequality follows from Cauchy--Schwarz's inequality and the triangle inequality.
 Combining this inequality with the fact $\theta_{\tau(k)}\leq\theta^*$, we have
    \begin{equation*}
        \norm{\xv_{\tau(k)}-\zv^*}\leq\frac{1}{\mu_f}\left(\norm{f{'}(\zv^*)}+\theta^*\norm{g{'}(\zv^*)}\right),
    \end{equation*}
    which implies that the sequence $\{\|{\xv_{\tau(k)}-\zv^*}\|\}_{k\geq k_1}$ is bounded, and hence so is $\{\xv_{\tau(k)}\}_{k\geq k_1}$.
    Consequently, since $h$ is continuous, the sequence $\{h(\xv_{\tau(k)})\}_{k\geq k_1}$ is also bounded. Moreover, we note from the definition of $\xv_{k+1}$ that
    \begin{align*}
        \norm{\xv_{\tau(k)+1}-\zv^*} \leq& \norm{\xv_{\tau(k)}-\zv^*} + \frac{\sigma_{\tau(k)}\|\dv_{\tau(k)}\|}{\max\{1,\|\dv_{\tau(k)}\|\}} + \frac{(h(\xv_{\tau(k)})-h^*)\|h'(\xv_{\tau(k)})\|}{(\max\{1,\|h'(\xv_{\tau(k)})\|\})^2}
        \\
        \leq&\norm{\xv_{\tau(k)}-\zv^*}+\sigma_{\tau(k)}+h(\xv_{\tau(k)})-h^*,
    \end{align*}
    for all $k\geq k_1$. By the assumption on $\{\sigma_k\}_{k\geq1}$, the sequence $\{\|{\xv_{\tau(k)+1}-\zv^*}\|\}_{k\geq k_1}$ is bounded.
    Then, by the definition of $\varphi_k$ and the relation \eqref{eq1.3-MSM}, the sequence $\{\varphi_{{\tau(k)}}\}_{k\geq k_1}$ is bounded, and hence so is $\{\varphi_k\}_{k\geq k_1}$. 
    Consequently, we can conclude the boundedness of the sequence  $\{\xv_k\}_{k\geq 1}$, as desired. 
\end{proof}

The boundedness of the sequence $\{\xv_k\}_{k\geq1}$ implies that the sequence $\{\theta_k\}_{k\geq1}$ is also bounded. In addition, we can ensure that
the subdifferentials of $f-\theta_kg$, and $ h$ are bounded sets on $\{\xv_k\}_{k\geq1}$, as summarized in the following proposition:

\begin{proposition}\label{proposition1-MSM}
There exists a constant $\overline{C}>0$ such that
\begin{align*}
\overline{C}:=\sup_{k\geq1}\left\{\norm{\xv}:\xv\in \partial h(\xv_k) \cup \partial (f-\theta_k g)(\xv_k)\right\}.
\end{align*}
For simplicity of notation, we set $\overline{D}:=\max\{1,\overline{C}\}$.
\end{proposition}

\begin{theorem}\label{thm1-MSM}
    Let $\{\xv_k\}_{k\geq1}$ be a sequence generated by \nameref{algorithm1} with the stepsize $\{\beta_k\}_{k\geq1}$ given by \eqref{beta} and the stepsize $\{\alpha_k\}_{k\geq1}$ given by $\alpha_k:=\frac{\sigma_k}{\max\{1,\norm{\dv_k}\}}$ for all $k\geq1$, where $\{\sigma_k\}_{k\geq1}$ is a sequence of positive real numbers. 
Suppose that $f$ is $\mu_f$-strongly convex. Then the following statements hold:
    \begin{itemize}
        \item [(i)] If the sequence $\{\sigma_k\}_{k\geq1}$ is given by $\sigma_k:=\frac{2\overline{D}}{\mu_f(k+1)}$ for all $k\geq1$, then, for all $N\geq1$, we have
    \begin{equation*}
    \min_{1\leq k \leq N}\frac{\theta_k}{\max\{1,\norm{\dv_k}\}}-\theta^*\leq \frac{8\overline{D}}{\mu_f m_l(N+1)}.
\end{equation*}
\item[(ii)] If $\sum_{k=1}^\infty\sigma_k=\infty$ and $\sum_{k=1}^\infty\sigma_k^2<\infty$, then the sequence $\{\xv_k\}_{k\geq1}$ converges to $\zv^*$. 
    \end{itemize}   
\end{theorem}

\begin{proof} \textit{(i)} 
By the strong convexity of the function $f$, we have $\innerprod{f'(\xv_k)}{\zv^*-\xv_k}\leq f(\zv^*)-f(\xv_k)-\frac{\mu_f}{2}\norm{\xv_k-\zv^*}^2$. Combining this inequality with the subgradient inequality for $-g$ and the bounds in Proposition \ref{proposition1-MSM}, we deduce that the inequality \eqref{eq10} becomes
 \begin{align}\label{eq1-wbd}
    \norm{\xv_{k+1}-\zv^*}^2 
    \leq&
    \left(1-\frac{\mu_f\sigma_k}{\overline{D}}\right)\norm{\xv_k-\zv^*}^2 - \frac{1}{12}\norm{\xv_k-\xv_{k+1}}^2+ \frac{2\sigma_kg(\zv^*)}{\max\{1,\norm{\dv_k}\}}\left(\theta^*-\theta_k \right)\nonumber\\
    &-\frac{(h(\xv_k)-h^*)^2}{2\overline{D}^2}+ 4 \sigma_k^2,
\end{align}  
for all $k\geq1$. Rearranging this inequality and multiplying both sides by $\frac{k}{\sigma_k}$ with $\sigma_k:=\frac{2\overline{D}}{\mu_f(k+1)}$, we obtain
    \begin{align*}
    k\left(\frac{\theta_k}{\max\{1,\norm{\dv_k}\}}-\theta^*\right) \leq& \frac{1}{2g(\zv^*)}\Big[\frac{\mu_fk(k-1)}{2\overline{D}}\norm{\xv_k-\zv^*}^2\\
    &-\frac{\mu_fk(k+1)}{2\overline{D}}\norm{\xv_{k+1}-\zv^*}^2+\frac{8\overline{D}}{\mu_f}\Big],
\end{align*}
for all $k\geq1$.
Summing the above inequality over $k$ from $1$ to $N$, we obtain
\begin{equation*}
    \min_{1\leq k \leq N}\frac{\theta_k}{\max\{1,\norm{\dv_k}\}}-\theta^*\leq \frac{8\overline{D}}{\mu_f m_l(N+1)}.
\end{equation*}

\textit{(ii)} 
The proof is similar to that of Theorem \ref{thm1-SC}, except that we use inequality \eqref{eq1-wbd} instead of inequality \eqref{eq8}. To be precise, as in Theorem \ref{thm1-SC}, we divide the proof into two cases with some additional details as follows:

  \indent\textbf{Case 1:} Suppose that there exists $k_0\geq1$ such that the sequence $\{\norm{\xv_k-\zv^*}^2\}_{k\geq k_0}$ is nonincreasing. Then $\lim_{k\to\infty}\norm{\xv_k-\zv^*}$ exists.  Rearranging inequality \eqref{eq1-wbd}, omitting the negative terms, and using the bounds in Proposition \ref{proposition1-MSM}, we obtain, for all $k\geq1$,
      \begin{align*}
          \frac{(h(\xv_k)-h^*)^2}{2\overline{D}^2} \leq \norm{\xv_{k}-\zv^*}^2 - \norm{\xv_{k+1}-\zv^*}^2 + 2m_u\overline{B}\sigma_k +4\sigma_k^2,
      \end{align*}
      where $\overline{B}:=\sup_{k\geq1}\left\{\left|\theta_k-\theta^*\right|\right\} $.
      Thus, 
      we have $\lim_{k\to\infty}h(\xv_k)=h^*$. Moreover, we obtain from the inequality \eqref{eq1-wbd}, for all $k\geq1$,
  \begin{align*}
      {2g(\zv^*) \sigma_k}\left(\theta_k-\theta^*\right) 
      \leq \overline{D}\left(\norm{\xv_{k}-\zv^*}^2 - \norm{\xv_{k+1}-\zv^*}^2 +4\sigma_k^2\right),
  \end{align*}
  which implies  $\liminf_{k\to\infty}\theta_k\leq\theta^*$. Note that the boundedness of sequence $\{\xv_k\}_{k\geq1}$ guarantees that there exists a subsequence $\{\xv_{k_l}\}_{l\geq1}$ of $\{\xv_k\}_{k\geq1}$ such that $\lim_{l\to\infty} \theta_{k_l}=\liminf _{k\to\infty}\theta_{k}$ and $\lim_{l\to\infty}\xv_{k_l}=\hat{\xv}\in\R^n$.
    It follows that $\hat{\xv}\in X_0$ and 
    $h(\hat{\xv})=\lim_{l\to\infty} h(\xv_{k_l})=h^*$, which implies that $\hat{\xv}\in X$. 
    Furthermore, we have
        $\frac{f(\hat{\xv})}{g(\hat{\xv})}=\lim_{l\to\infty}\theta_{k_l}=\liminf_{k\to\infty} \theta_{k}\leq \theta^*.$
    This means that $\hat{\xv}\in \mathcal{Z}$, and hence $\hat{\xv}=\zv^*$.
    Consequently, we can conclude that the sequence $\{\xv_k\}_{k\geq1}$ converges to $\zv^*$.
    
   \indent\textbf{Case 2:} Suppose that there exists a subsequence $\{\norm{\xv_{k_p}-\zv^*}^2\}_{p\geq1}$ of $\{\norm{\xv_k-\zv^*}^2\}_{k\geq1}$ such that $\norm{\xv_{k_p}-\zv^*}^2<\norm{\xv_{k_p+1}-\zv^*}^2$ for all $p\geq1$. Let $\{\tau(k)\}_{k\geq k_1}$ be defined as in Proposition \ref{prop_tau}.
   Then, we obtain
   \begin{equation}\label{eq2-wbd}
        \norm{\xv_{\tau(k)}-\zv^*}^2<\norm{\xv_{\tau(k)+1}-\zv^*}^2\quad\text{and}\quad\norm{\xv_{k}-\zv^*}^2<\norm{\xv_{\tau(k)+1}-\zv^*}^2,
    \end{equation}
    for all $k\geq k_1$. From inequalities \eqref{eq1-wbd} and \eqref{eq2-wbd}, we have for all $k\geq k_1$ 
    \begin{align*}
          \frac{(h(\xv_{\tau(k)})-h^*)^2}{2\overline{D}^2} + \frac{1}{12}\norm{\xv_{\tau(k)}-\xv_{\tau(k)+1}}^2 
          \leq 2m_u\overline{B}
\sigma_{\tau(k)}+4\sigma_{\tau(k)}^2,
      \end{align*}
      where $\overline{B}:=\sup_{k\geq1}\left\{\left|\theta_k-\theta^*\right|\right\} $.
      It follows that $\lim_{k\to\infty}h(\xv_{\tau(k)})=h^*$ and $\lim_{k\to\infty}\norm{\xv_{\tau(k)}-\xv_{\tau(k)+1}}=0$. Moreover, we derive that
${2g(\zv^*) }\left(\theta_{\tau(k)}-\theta^*\right) 
      \leq 4{\overline{D}}\sigma_{\tau(k)},$
for all $k\geq k_1$, which yields
$\limsup_{k\to\infty}\theta_{\tau(k)}\leq \theta^*$.
    Next, we choose a subsequence $\{\xv_{\tau(k_l)}\}_{l\geq1}$ of $\{\xv_{\tau(k)}\}_{k\geq1}$ arbitrarily. It follows that
$\limsup_{l\to\infty}\theta_{\tau(k_l)}\leq\limsup_{k\to\infty}\theta_{\tau(k)}.$
    Since the sequence $\{\xv_{\tau(k_l)}\}_{l\geq1}$ is bounded, there exists a subsequence $\{\xv_{\tau({k_l}_j)}\}_{j\geq1}$ of $\{\xv_{\tau(k_l)}\}_{l\geq1}$ such that $\lim_{j\to\infty}\xv_{\tau({k_l}_j)}=\hat{\xv}\in\R^n$.
    Consequently, we obtain that $\hat{\xv}\in X_0$ and $h(\hat{\xv})=\lim_{j\to\infty} h(\xv_{\tau({k_l}_j)})=h^*$, which implies $\hat{\xv}\in X$. 
    Moreover, we derive that
        $\frac{f(\hat{\xv})}{g(\hat{\xv})}=\lim_{j\to\infty}\theta_{\tau({k_l}_j)} \leq \theta^*.$
    This means that $\hat{\xv}\in \mathcal{Z}$, and so, $\hat{\xv}=\zv^*$.  
    Therefore, the sequence $\{\xv_{\tau({k_l}_j)}\}_{j\geq1}$ converges to $\zv^*$. By a similar argument, any other convergent subsequence $\{\xv_{\tau({k_l}_m)}\}_{m\geq1}$ of $\{\xv_{\tau({k_l})}\}_{l\geq1}$ also converges to $\zv^*$.
    It follows that the sequence $\{\xv_{\tau({k_l})}\}_{l\geq1}$ converges to $\zv^*$. Since $\{\xv_{\tau({k_l})}\}_{l\geq1}$ is an arbitrary subsequence of $\{\xv_{\tau({k})}\}_{k\geq k_1}$, we obtain that $\lim_{k\to\infty}\norm{\xv_{\tau({k})}-\zv^*}=0$. Combining this with the fact that $\lim_{k\to\infty}\norm{\xv_{\tau(k)}-\xv_{\tau(k)+1}}=0$, we ensure that the sequence $\{\xv_k\}_{k\geq1}$ converges to $\zv^*$.   
\end{proof}

\section{Extension to bilevel sum-of-ratios optimization problems}\label{Extension}

Throughout this section, we denote $[S]:=\{1,2,\ldots,S\}$ and $[I_i]:=\{1,2,\ldots,I_i\}$ for all $i\in[S]$, in which $S$ denotes the total number of users and $I_i$ denotes the number of component functions associated with user $i$. The extended problem is formulated as

\begin{equation}\tag{$SP$}
\label{mainproblem2}			
\begin{array}{ll}
\mathrm{minimize}\hskip0.2cm\indent  \displaystyle F(\xv):=\sum_{i=1}^S \sum_{{j_i}=1}^{I_i}\frac{f_{i,{j_i}}(\xv)}{g_{i,{j_i}}(\xv)},\\
\mathrm{subject \hskip0.2cm to}\indent \displaystyle  \xv\in X,
\end{array}
\end{equation}
where $X$ is the solution set of problem \eqref{mainproblem-inner}. We assume that the following conditions hold:
\begin{assumption} \label{assumption1} Throughout this section, we assume that
\begin{itemize}
    \item[(B1)] $X_0\subset\R^n$ is a nonempty, 
    compact, and convex set, with a metric projection $P_{X_0}(x)$ that is explicitly computable for all $\xv\in\mathbb{R}^n$.
    \item[(B2)]  
    $f_{i,{j_i}}:\R^n\to\R$, $i\in[S]$, ${j_i}\in [I_i]$, are convex functions and each $ f_{i,{j_i}}(\xv)\geq0$ for all $\xv\in X_0$.
    \item[(B3)]  
    $g_{i,{j_i}}:\R^n\to\R$, $i\in[S]$, ${j_i}\in [I_i]$,  are concave functions and 
    each $g_{i,{j_i}}(\xv)>0$ 
    for all $\xv\in X_0$.
    \item[(B4)]  
    $h:\R^n\to\R$ is a convex function.
\end{itemize}
\end{assumption}

For each user $i\in [S]$, the function $F_i:X_0\to\R$ is the sum of all component functions of user $i$, given by 
\begin{equation*}
F_i(\xv):=\sum_{{j_i}=1}^{I_i}\frac{f_{i,{j_i}}(\xv)}{g_{i,{j_i}}(\xv)}\quad\text{for all $\xv\in X_0$},
\end{equation*}
where $\frac{f_{i,{j_i}}}{g_{i,{j_i}}}$ is the $j_i$-th fractional component of user $i$. Moreover,  $m:=\sum_{i=1}^S I_i$ denotes the total number of outer-level component functions. Here, $h^*:=\min_{\xv\in X_0}h(\xv)$, while $F^*$ and $\mathcal{U}$ denote the optimal value and the  solution set of problem \eqref{mainproblem2}, respectively.

Noted that, since $X$ is nonempty compact and convex and each functions $\frac{f_{i,{j_i}}}{g_{i,{j_i}}}$ in continuous on $X_0$ for all $i\in[S]$ and ${j_i}\in [I_i]$, the solution set $\mathcal{U}$ is nonempty. Furthermore, by arguments similar to those in Section \ref{SM-section}, each $f_{i,{j_i}}$ is bounded on $X_0$ and each $g_{i,{j_i}}$ is bounded above and below by positive constants on $X_0$ for all $i\in[S]$ and ${j_i}\in [I_i]$. Moreover, 
 the subdifferentials of $f_{i,{j_i}}$, $-g_{i,{j_i}}$, and $h$ are nonempty and bounded on $X_0$ can be guaranteed for all $i\in[S]$ and ${j_i}\in [I_i]$. We formally state these results in the following proposition.

\begin{proposition}\label{prop-bdd-E} 
 The following statements hold:
\begin{itemize}
\item[(i)] There exist constants $M_f,M_l,M_u>0$ such that
\begin{equation*}
f_{i,{j_i}}(\xv)\leq M_f
   \hspace{2mm} \text{and} \hspace{2mm} M_l\leq g_{i,{j_i}}(\xv)\leq M_u,
\end{equation*}
 for all $\xv\in X_0$, $i\in[S]$ and ${j_i}\in [I_i]$. Moreover, we set $\mathcal{M}:=\frac{mM_f}{M_l}$. 
\item[(ii)] There exists a constant $C_h>0$ such that  $\|h'(\xv)\|\leq
    C_h$ for all $\xv\in X_0$ and $h'(\xv)\in\partial h(\xv)$. 
\item [(iii)] There exists a constant $C_F>0$ such that $$\norm{f'_{i,{j_i}}(\xv)}+\frac{f_{i,{j_i}}(\xv)}{g_{i,{j_i}}(\xv)}\norm{g'_{i,{j_i}}(\xv)}\leq C_F$$
for all $\xv\in X_0$, $i\in[S]$, ${j_i}\in [I_i]$ $f'_{i,{j_i}}(\xv)\in\partial f_{i,{j_i}}(\xv)$ and $g'_{i,{j_i}}(\xv)\in\partial (-g_{i,{j_i}})(\xv)$.
\end{itemize}
\end{proposition}

The proposed method is detailed below.
\vskip0.2cm
\begin{algorithm}[H]
	\SetAlgoLined
	\textbf{Initialization}: Choose stepsize sequences $\{\alpha_k\}_{k\geq1}\subset(0,\infty)$ and $\{\beta_k\}_{k\geq1}\subset(0,\infty)$, and an initial point $\xv_1 \in X_0$. 
	
	\textbf{Iterative Step}: For a current iterate $\xv_k\in X_0$ ($k\geq1$), update $\xv_{k+1}$ as follows:

    \textbf{Step 1.} Choose $h'(\xv_{k})\in\partial h(\xv_k)$.
    
    \textbf{Step 2.} For each user $i\in[S]$, set $\xv^k_{i,1}:=\xv_k$.

   \hspace{5mm}\textbf{Step 2.1.} For $j_i\in[I_i]$, compute
	\begin{equation*}
	\xv^k_{i,{j_i+1}} := P_{X_0}\left[\xv^k_{i,{j_i}}-\alpha_{k}f'_{i,{j_i}}(\xv^k_{i,{j_i}}) 
    -\alpha_{k}\theta^k_{i,{j_i}}g'_{i,{j_i}}(\xv^k_{i,{j_i}})-\frac{\beta_k}{m}h'(\xv_{k})
    \right],
	\end{equation*}
    \hspace{5mm}where $\displaystyle\theta^k_{i,{j_i}}:=\frac{f_{i,{j_i}}(\xv^k_{i,{j_i}})}{g_{i,{j_i}}(\xv^k_{i,{j_i}})}$,
     $f'_{i,{j_i}}(\xv^k_{i,{j_i}})\in\partial f_{i,{j_i}}(\xv^k_{i,{j_i}})$, and $g'_{i,{j_i}}(\xv^k_{i,{j_i}})\in\partial (-g_{i,{j_i}})(\xv^k_{i,{j_i}})$.\\

    \hspace{5mm}\textbf{Step 2.2.} Set $\xv^k_i:=\xv^k_{i,{I_i+1}}$.\\

    \textbf{Step 3.} Compute  
    \begin{equation*}
    \xv_{k+1}:=\frac{1}{S}\sum_{i=1}^S \xv^k_{i}.
    \end{equation*}
	
	Update $k:=k+1$ and go to \textbf{Step 1}.
	\caption{Bilevel Federated Incremental Subgradient Splitting Method  (in short, Bi-FISSM)}
	\namedlabel{algorithm2}{Bi-FISSM} 
\end{algorithm}
\vskip0.5cm

In iteration $k$, the algorithm begins by broadcasting the current iterate $\xv_k$ and an inner-level subgradient $h'(\xv_k)$ from the central server to all $S$ users. Upon receiving these values, each user $i$ performs \nameref{algorithm1}-type updates cyclically over the components $F_i$ to compute its local iterate $\xv_i^k$. All local iterates are then transmitted back to the central server, which aggregates them to obtain the next global iterate $\xv_{k+1}$.

\vskip0.2cm

Before establishing the theoretical convergence of the proposed algorithm, we make some observations in the following remark.

\begin{remark}
 The following observations are in order:
\begin{itemize}
    \item [(i)] When $S=m$, \nameref{algorithm2} simplifies to \nameref{algorithm1}  deployed within a distributed framework. In this case, each user simultaneously performs a single local step and transmits the result back to the central server, while the central server must communicate with all $m$ users and store all received updates. Although a parallel update scheme may reduce computational runtime, the central server may experience computational overload from high communication and storage requirements where $m$ is very large.
    \item[(ii)] When $S=1$, \nameref{algorithm2} is conceptually similar to combining \nameref{algorithm1} with incremental techniques, but with a different update mechanics.  In this setting, the subgradient of the inner-level objective function is computed only once per iteration at the central server, rather than at every local step as in standard incremental schemes. Although this strategy reduces the burden on the central server, a single user must process all $m$ components cyclically, which leads to long computational runtime per iteration.
    \item[(iii)] \nameref{algorithm2} preserves the privacy of the component function of each user while allowing flexible  choices of $S$ and $I_i$, for all $i\in[S]$ to balance computational and communication workloads between the central server and the users. This flexibility can reduce both the computational runtime and the memory overhead.
\end{itemize}
\end{remark}

We are now in a position to present the main convergence result for \nameref{algorithm2}.

\begin{theorem}
Let $\{\xv_k\}_{k\geq1}$ be a sequence generated by \nameref{algorithm2}. The following statements hold:
    \begin{itemize}
        \item[(i)] For all $N\geq1$, we have \begin{align*}
        \min_{1\leq k \leq N}h(\xv_k)-h^*\leq\frac{S\mathrm{diam}^2(X_0)+2\widetilde{B}\sum_{k=1}^N\alpha_k+\mathcal{E}\sum_{k=1}^N\alpha_k^2+3 C_h^2\sum_{k=1}^N\beta_k^2}{2\sum_{k=1}^N \beta_k},
    \end{align*}
        \begin{align*}
        \min_{1\leq k\leq N} F(\xv_k)-F^*\leq\frac{S\mathrm{diam}^2(X_0)+\mathcal{E}\sum_{k=1}^N\alpha_k^2+3 C_h^2\sum_{k=1}^N\beta_k^2}{2M_u\sum_{k=1}^N \alpha_k}+\mathcal{M},
    \end{align*}
    where $\widetilde{B}:=\sup_{k\geq1}\left\{\left|F^* - F(\xv_k)+\mathcal{M}\right|\right\}$ and $\mathcal{E}:={(1+2m)mC_F^2}$.
    \item[(ii)] If $\sum_{k=1}^\infty\alpha_k=\infty$,   $\sum_{k=1}^\infty\alpha_k^2<\infty$ and $\sum_{k=1}^\infty\beta_k^2<\infty$, then $\displaystyle \liminf_{k\to\infty}F(\xv_k)\leq F^*+\mathcal{M}.$
\end{itemize}
\end{theorem}

\begin{proof} 
\textit{(i)} By reasoning similar to that in the proof of Theorem \ref{thm1}\textit{(i)}, we deduce
\begin{align}\label{eq16}
    \|\xv^k_{i,{j_i+1}}-\zv\|^2 \leq& \|\xv^k_{i,{j_i}}-\zv\|^2 - \|\xv^k_{i,{j_i}}-\xv^k_{i,{j_i+1}}\|^2 + 2\alpha_k \innerprod{f'_{i,{j_i}}(\xv^k_{i,{j_i}})}{\zv-\xv^k_{i,{j_i+1}}}\nonumber \\
    &+ 2\alpha_k\theta^k_{i,{j_i}}\innerprod{g'_{i,{j_i}}(\xv^k_{i,{j_i}})}{\zv-\xv^k_{i,{j_i+1}}} + \frac{2\beta_k}{m}\innerprod{h'(\xv_k)}{\zv-\xv^k_{i,{j_i+1}}},
\end{align}
for all $k\geq1$, $\zv\in \mathcal{U}$, $i\in[S]$, and $j_i\in [I_i]$.
Combining the subgradient inequality and Young's inequality with the bounds in Proposition \ref{prop-bdd-E}, we obtain the two inequalities:
\begin{align}\label{eq16.1}
    &2\alpha_k \innerprod{f'_{i,{j_i}}(\xv^k_{i,{j_i}})+\theta^k_{i,{j_i}}g'_{i,{j_i}}(\xv^k_{i,{j_i}})}{\zv-\xv^k_{i,{j_i+1}}} \nonumber\\
    &\qquad\leq 2\alpha_k(f_{i,{j_i}}(\zv)-\theta^k_{i,{j_i}}(g_{i,{j_i}}(\zv))+2\alpha_k \innerprod{f'_{i,{j_i}}(\xv^k_{i,{j_i}})+\theta^k_{i,{j_i}}g'_{i,{j_i}}(\xv^k_{i,{j_i}})}{\xv^k_{i,{j_i}}-\xv^k_{i,{j_i+1}}}\nonumber\\
    &\qquad\leq2{g_{i,{j_i}}(\zv)}\alpha_k \left(\frac{f_{i,{j_i}}(\zv)}{g_{i,{j_i}}(\zv)}-\theta^k_{i,{j_i}}\right)
    +\|\xv^k_{i,{j_i}}-\xv^k_{i,{j_i+1}}\|^2+ C_F^2\alpha_k^2,
\end{align}
and
\begin{align}\label{eq16.2}
    \frac{2\beta_k}{m}\innerprod{h'(\xv_k)}{\zv-\xv^k_{i,{j_i+1}}} 
    \leq& \frac{2\beta_k}{m}(h^*-h(\xv_k))+\frac{2\beta_k}{m}\innerprod{h'(\xv_k)}{\xv_k-\xv^k_{i,{j_i+1}}}\nonumber\\
    \leq& \frac{2\beta_k}{m}(h^*-h(\xv_k))+\frac{1}{m }\|\xv_k-\xv^k_{i,{j_i}+1}\|^2+\frac{C_h^2\beta_k^2}{m},
\end{align}
for all $k\geq1$, $\zv\in \mathcal{U}$, $i\in[S]$, and $j_i\in [I_i]$.
Furthermore, applying Proposition \ref{prop-bdd-E},  we have
\begin{align}\label{eq16.3}
   {g_{i,{j_i}}(\zv)} \left(\frac{f_{i,{j_i}}(\zv)}{g_{i,{j_i}}(\zv)}-\theta^k_{i,{j_i}}\right) \leq M_u\frac{f_{i,{j_i}}(\zv)}{g_{i,{j_i}}(\zv)} 
   \leq M_u \left(\frac{f_{i,{j_i}}(\zv)}{g_{i,{j_i}}(\zv)}-\frac{f_{i,{j_i}}(\xv_k)}{g_{i,{j_i}}(\xv_k)}+\frac{M_f}{M_l}\right),
\end{align}
for all $k\geq1$, $\zv\in \mathcal{U}$, $i\in[S]$, and $j_i\in [I_i]$.
Applying obtained inequalities \eqref{eq16.1}-\eqref{eq16.3} to inequality \eqref{eq16}, we obtain 
\begin{align*}
    \|\xv^k_{i,{j_i+1}}-\zv\|^2 
    \leq& \|\xv^k_{i,{j_i}}-\zv\|^2 +\frac{1}{m}\|\xv_k-\xv^k_{i,{j_i}+1}\|^2 + 2M_u\alpha_k\left(\frac{f_{i,{j_i}}(\zv)}{g_{i,{j_i}}(\zv)}-\frac{f_{i,{j_i}}(\xv_k)}{g_{i,{j_i}}(\xv_k)}+\frac{M_f}{M_l}\right)\nonumber\\
    &+ \frac{2\beta_k}{m}(h^*-h(\xv_k)) +  C_F^2\alpha_k^2 +\frac{C_h^2\beta_k^2}{m}.
\end{align*}
Next, we examine the second term on the right-hand side of the inequality above. For all $k\geq1$, $i\in[S]$, and $j_i\in [I_i]$, we observe that
\begin{align*}
    \|\xv_k-\xv^k_{i,{j_i}+1}\|^2 
    =& \|\xv^k_{i,{1}}-\xv^k_{i,{j_i}+1}\|^2 \\
    \leq& j_i\sum_{l=1}^{j_i}\|\xv^k_{i,l}- \xv^k_{i,l+1}\|^2
    \leq m\sum_{l=1}^{m}\|\xv^k_{i,l}- \xv^k_{i,l+1}\|^2
    \leq 2m^2C_F^2\alpha_k^2+2C_h^2\beta_k^2,
\end{align*}
and hence
\begin{align*}
    \|\xv^k_{i,{j_i+1}}-\zv\|^2 
    \leq& \|\xv^k_{i,{j_i}}-\zv\|^2 + 2M_u\alpha_k\left(\frac{f_{i,{j_i}}(\zv)}{g_{i,{j_i}}(\zv)}-\frac{f_{i,{j_i}}(\xv_k)}{g_{i,{j_i}}(\xv_k)}+\frac{M_f}{M_l}\right)+ \frac{2\beta_k}{m}(h^*-h(\xv_k))\nonumber\\
    & + (1+2m) C_F^2\alpha_k^2 +\frac{3C_h^2\beta_k^2}{m},
\end{align*}
for all $k\geq1$, $\zv\in \mathcal{U}$, $i\in[S]$, and $j_i\in [I_i]$.
For each user $i\in[S]$, summing this inequality over $j_i=1,\ldots,I_i$, we obtain
\begin{align*}
    \| \xv^k_i-\zv\|^2 \leq& \|\xv^k-\zv\|^2  
+ 2M_u\alpha_k\left( F_i(\zv) - F_i(\xv_k)+\frac{I_iM_f}{M_l}\right)+ \frac{2I_i \beta_k}{m}(h^*-h(\xv_k)) \\
&+ (1+2m) I_iC_F^2\alpha_k^2 +\frac{3I_iC_h^2\beta_k^2 }{m}, 
\end{align*}
for all $k\geq1$ and $\zv\in \mathcal{U}$. Summing this inequality over $i\in[S]$ and dividing by $S$, we obtain
\begin{align}\label{eq16.4}
    \|\xv_{k+1}-\zv\|^2
    \leq& \|\xv_{k}-\zv\|^2+ \frac{2M_u\alpha_k}{S}( F^* -  F(\xv_k)+\mathcal{M})+ \frac{2\beta_k}{S}(h^*-h(\xv_k))\nonumber\\
    &+\frac{\mathcal{E}}{S}\alpha_k^2+\frac{3 C_h^2}{S}\beta_k^2,
\end{align}
for all $k\geq1$ and $\zv\in \mathcal{U}$.
    Rearranging the above inequality and and summing it over $k$ from $1$ to $N$, we have
    \begin{align*}
       \sum_{k=1}^N {2\beta_k}(h(\xv_k)-h^*) \leq S\norm{\xv_1-\zv}^2+2M_u\widetilde{B}\sum_{k=1}^N\alpha_k+\mathcal{E}\sum_{k=1}^N\alpha_k^2+3 C_h^2\sum_{k=1}^N\beta_k^2,
    \end{align*}
    for all $\zv\in \mathcal{U}$,
    which implies 
    \begin{align*}
        \min_{1\leq k \leq N}h(\xv_k)-h^*\leq\frac{S\text{diam}^2(X_0)+2\widetilde{B}\sum_{k=1}^N\alpha_k+\mathcal{E}\sum_{k=1}^N\alpha_k^2+3 C_h^2\sum_{k=1}^N\beta_k^2}{2\sum_{k=1}^N \beta_k}.
    \end{align*}
In addition, from inequality \eqref{eq16.4}, we obtain
\begin{align}\label{eq17}
    \sum_{k=1}^N2M_u\alpha_k( F(\xv_k)- F^*-\mathcal{M})\leq   S\norm{\xv_1-\zv}^2+\mathcal{E}\sum_{k=1}^N\alpha_k^2+3 C_h^2\sum_{k=1}^N\beta_k^2,
\end{align}
for all $\zv\in \mathcal{U}$, which implies 
    \begin{align*}
        \min_{1\leq k\leq N} F(\xv_k)-F^*\leq\frac{S\text{diam}^2(X_0)+\mathcal{E}\sum_{k=1}^N\alpha_k^2+3 C_h^2\sum_{k=1}^N\beta_k^2}{2M_u\sum_{k=1}^N \alpha_k}+\mathcal{M}.
    \end{align*}
\textit{(ii)} 
Suppose that $\sum_{k=1}^\infty\alpha_k=\infty$,   $\sum_{k=1}^\infty\alpha_k^2<\infty$ and $\sum_{k=1}^\infty\beta_k^2<\infty$. From inequality \eqref{eq17}, 
we have $\sum_{k=1}^\infty\alpha_k( F(\xv_k)- F^*-\mathcal{M})<\infty$, which implies
$\liminf_{k\to\infty}F(\xv_k)\leq F^*+\mathcal{M}.$
\end{proof}

Since a subgradient of $h$ is evaluated only once per iteration, whereas the ratios are updated at every local step, the convergence analysis under Polyak's stepsize rule cannot be directly applied to this setting. Therefore, we establish only the upper bounds on the gap between the best-achieved function values and the optimal values for the objective functions at both levels, and the convergence of the generated sequence remains an open question.
In addition, as in the single-ratio case, the nonnegativity of $F(\xv_k)-F^*$  cannot be guaranteed for all $k\geq1$ owing to the bilevel structure. Furthermore, since $F$ is a finite sum of ratios, the nonnegativity of $\theta^k_{i,{j_i}}-\frac{f_{i,{j_i}}(\zv)}{g_{i,{j_i}}(\zv)}$ cannot be ensured for all $k\geq1$, $\zv\in \mathcal{U}$ and for all $i\in[S]$, ${j_i}\in [I_i]$, which is why we make use of inequality \eqref{eq16.3}. Consequently, under diminishing stepsize rules $\{\alpha_k\}_{k\geq1}$ and $\{\beta_k\}_{k\geq1}$,
we obtain $\liminf_{k\to\infty}F(\xv_k)\leq F^*+\mathcal{M}$, where $\mathcal{M}$ can be interpreted as an error bound on the performance of FSM.

\section{Numerical examples}\label{examples}

In this section, we present numerical experiments to illustrate the performance of the proposed method for solving bilevel fractional programming problems.
All numerical experiments were carried out in Python 3.13.18 with NumPy 2.4.6 and SciPy 1.16.3 on Google Colaboratory, sing an Intel Xeon CPU at 2.20\,GHz with $2$ cores and $12$\,GB of RAM. 
To ensure a fair comparison of running times, all methods were run within the same session.

As a test problem, we consider a bilevel fractional program in which the outer level minimizes the ratio of a convex quadratic function to a linear function, and the inner level is a box-constrained least absolute deviations problem. Specifically, we consider the quadratic--linear fractional
programming problem:
\begin{equation}\tag{QLFP}			
\begin{array}{ll}\label{eq:outer}
\mathrm{minimize}\hskip0.2cm\indent  \displaystyle \frac{0.5\innerprod{\xv}{Q\xv}}{\innerprod{\dv}{\xv}},\\
\mathrm{subject \hskip0.2cm to}\indent \displaystyle  \xv\in X,
\end{array}
\end{equation}
where $X$ is the solution set of the least absolute
deviations problem:
\begin{equation}\tag{LAD}
\begin{array}{ll}\label{eq:inner}
\mathrm{minimize} & \norm{A\yv-\bv}_1,\\
\mathrm{subject\ to} & \yv\in X_0:=[10^{-3},10]^n,
\end{array}
\end{equation}
where $A\in \mathbb{R}^{m\times n}$ and $b\in\mathbb{R}^m$. Since $X_0$ is compact and $\norm{A\cdot-\bv}_1$ is continuous, we have $X$ is nonempty. We denote by $h^*$ the optimal value of \eqref{eq:inner}, and we generate $A$ and $\bv$ so that $X$ is not a singleton, since otherwise problem \eqref{eq:outer} would be trivial.
The matrix $Q$ is given by $Q=P^{T}P+nI_n$, where the entries of $P$ are randomly generated from the uniform distribution on $(0,1)$ and $I_n$ is the $n\times n$ identity matrix. The entries of
$\dv\in\mathbb{R}^n$ are randomly generated from the uniform distribution on $(1,10)$. Hence, problem \eqref{eq:outer} fits into the general setting of problem \eqref{mainproblem}. Moreover, since 
$f(\xv):=0.5\innerprod{\xv}{Q\xv}$ is $\lambda_{\min}(Q)$-strongly convex, it also satisfies the additional assumption of a strongly convex numerator. In addition, $X$ is a set of weak sharp minima for problem \eqref{eq:inner}.

We test \nameref{algorithm1} with the inner stepsize $\beta_k=\frac{h(\xv_k)-h^*}{(\max\{1,\|h'(\xv_k)\|\})^2}$ from Section \ref{SM with Polyak} and two outer stepsize rules. 
The first rule is the
diminishing stepsize $\alpha_k=\alpha_0/k^{p}$, 
for which we consider four
combinations of $\alpha_0$ and $p$.
The second uses the step
size derived in Theorem \ref{thm_SC_convergence} for the case of a strongly convex
numerator, namely $\alpha_k=\frac{3}{\mu(k+2)}$, where $\mu=\lambda_{\min}(Q)$ is the
strong convexity modulus of $f$.
We compare them with a Dinkelbach-type
method, referred to as Dinkelbach + IR-IG. This method updates the ratio
parameter by $\theta_{k+1}=f(\xv_k)/g(\xv_k)$, where $\xv_k$ is an approximate
solution of the subproblem
\begin{equation*}
    \min_{\xv\in X}\ f(\xv)-\theta_k g(\xv).  
\end{equation*}
In each Dinkelbach iteration, the subproblem is solved approximately by the
iteratively regularized incremental gradient (IR-IG) method \cite{AY19},
which handles the problem through the regularization
parameter $\lambda_k=\lambda_0/k^{0.3}$, with the step size
$\gamma_k=\gamma_0/k^{0.6}$. In addition, IR-IG is run for $500$ inner iterations.

The experiments are divided into two cases, namely the overdetermined case, in which the system $A\yv=\bv$ has no solution, and the underdetermined case,
in which it has infinitely many solutions. 
To evaluate the performance of the methods, we consider the outer-level
objective value $\theta_k:=f(\xv_k)/g(\xv_k)$, the inner-level gap
$\norm{A\xv_k-\bv}_1-h^*$, the norm $\norm{\xv_k}$ of the iterate, and the
relative change $\norm{\xv_{k+1}-\xv_k}/(\norm{\xv_k}+1)$ of the iterates. In each of the two cases below, we generate $100$ random instances using the seeds $1,\dots,100$. For each instance, all methods start from the initial point $\xv_1=(1,\dots,1)^{T}\in\mathbb{R}^n$ and are run for $10$ seconds. Every $50$ iterations, we record the above quantities together with the running time, which excludes the time spent computing these quantities. For Dinkelbach + IR-IG, an iteration refers to an iteration of IR-IG. Each curve shows the average over the $100$ instances on a common time grid. The parameters $\alpha_0$ and $p$ of \nameref{algorithm1}, as well as $\gamma_0$ and $\lambda_0$ of Dinkelbach + IR-IG, are specified separately for each case.

\subsection{Overdetermined case ($m > n$)}\label{over}

In this subsection, we take $n=50$ and $m=1000$, and set $A=A_1A_2$, where
$A_1$ is a $1000\times 30$ matrix and $A_2$ is a $30\times 50$ matrix whose
entries are drawn independently from the standard normal distribution
$\mathcal{N}(0,1)$.
The vector $\bv$ is given by $\bv=A\hat{\xv}+\boldsymbol{\epsilon}$, where
the entries of $\hat{\xv}\in\mathbb{R}^{n}$ and
$\boldsymbol{\epsilon}\in\mathbb{R}^{m}$ are randomly generated from the
uniform distributions on $(0.5,1.5)$ and $(-1,1)$, respectively.
In this experiment, \nameref{algorithm1} uses
$(\alpha_0,p)=(0.1,0.6)$, $(0.01,0.6)$, $(0.1,0.9)$, and
$(0.01,0.9)$, respectively, and Dinkelbach + IR-IG uses
$\gamma_0=0.1$ and $\lambda_0=0.1$.

By using a standard reformulation of the $\ell_1$-norm, the problem
\eqref{eq:inner} can be written as the linear program
\begin{equation*}
    \min_{\yv,\tv}\ \sum_{i=1}^{m}t_i
\quad\text{s.t.}\quad
-\tv\le A\yv-\bv\le\tv,\quad \yv\in X_0.
\end{equation*}
Indeed, every optimal solution $(\yv^*,\tv^*)$ satisfies
$t_i^*=|(A\yv^*-\bv)_i|$ for all $i=1,\dots,m$, so that the optimal value of the linear program equals $h^*$.
We solve this linear program with the open-source HiGHS solver to obtain $h^*$ for each instance. Over the $100$ instances, $h^*$ ranges from $467.82$ to $511.52$, with
mean $487.26$.

\begin{figure}[htbp]
    \centering
    \begin{subfigure}[b]{0.3\textwidth}
        \centering
        \includegraphics[width=\textwidth]{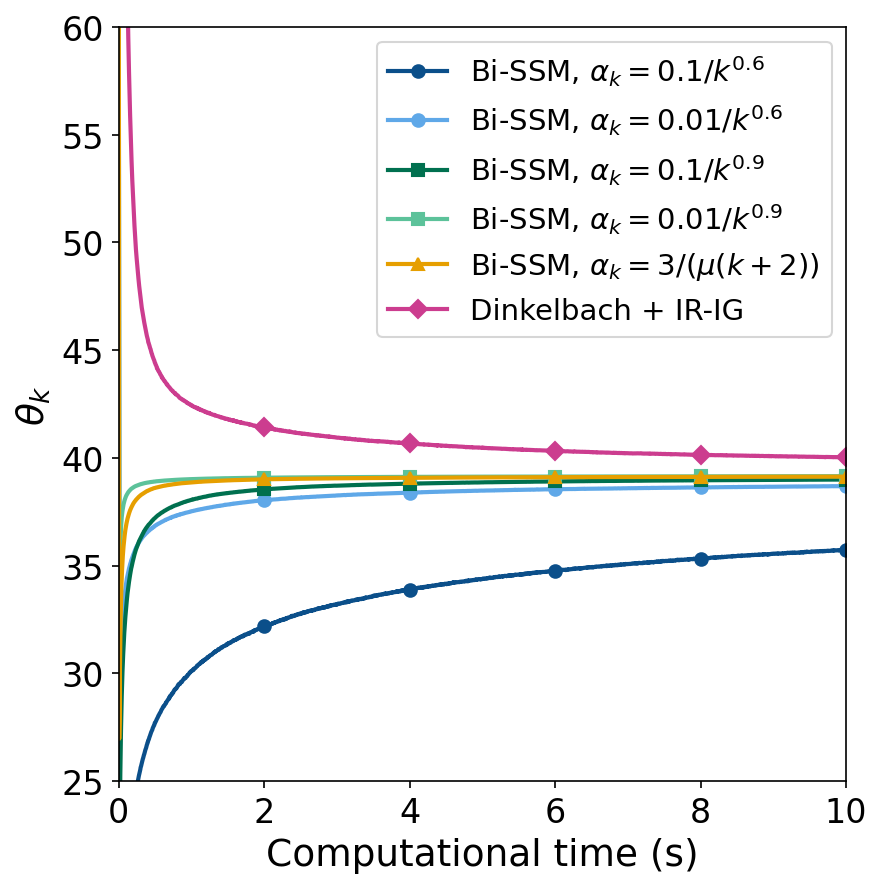}
        \caption{}
        \label{fig:over_obj_outer}
    \end{subfigure}
    \hspace{3mm}
    \begin{subfigure}[b]{0.3\textwidth}
        \centering
        \includegraphics[width=\textwidth]{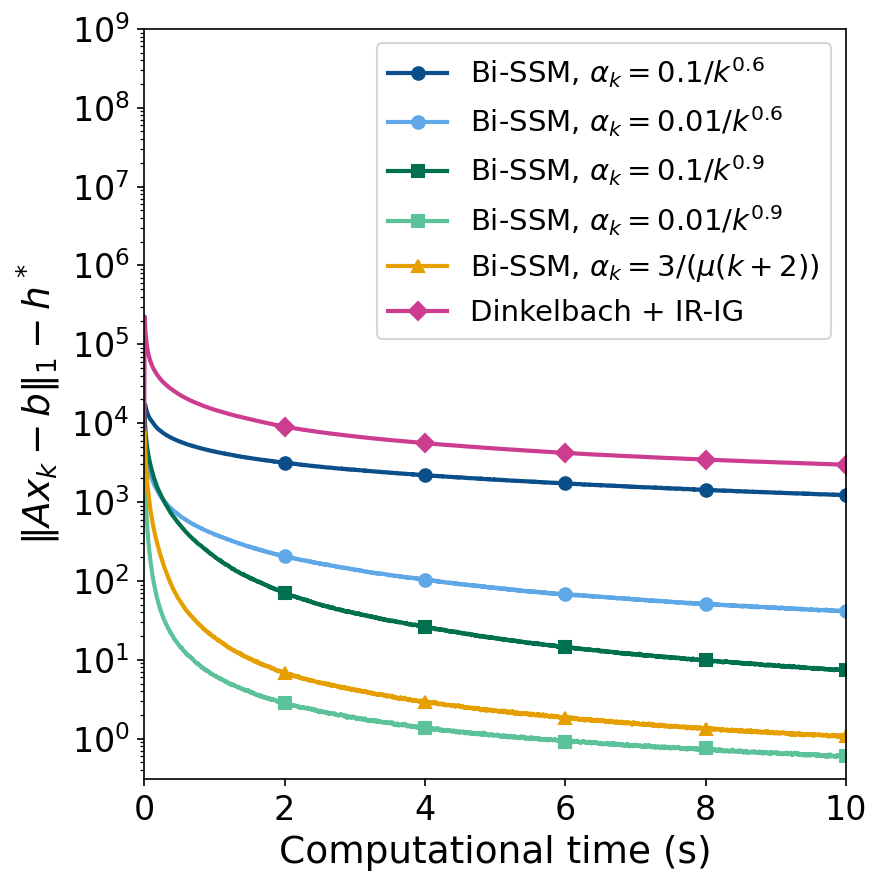}
        \caption{}
        \label{fig:over_gap_inner}
    \end{subfigure}

    \vspace{0.3cm} 

    \begin{subfigure}[b]{0.3\textwidth}
        \centering
        \includegraphics[width=\textwidth]{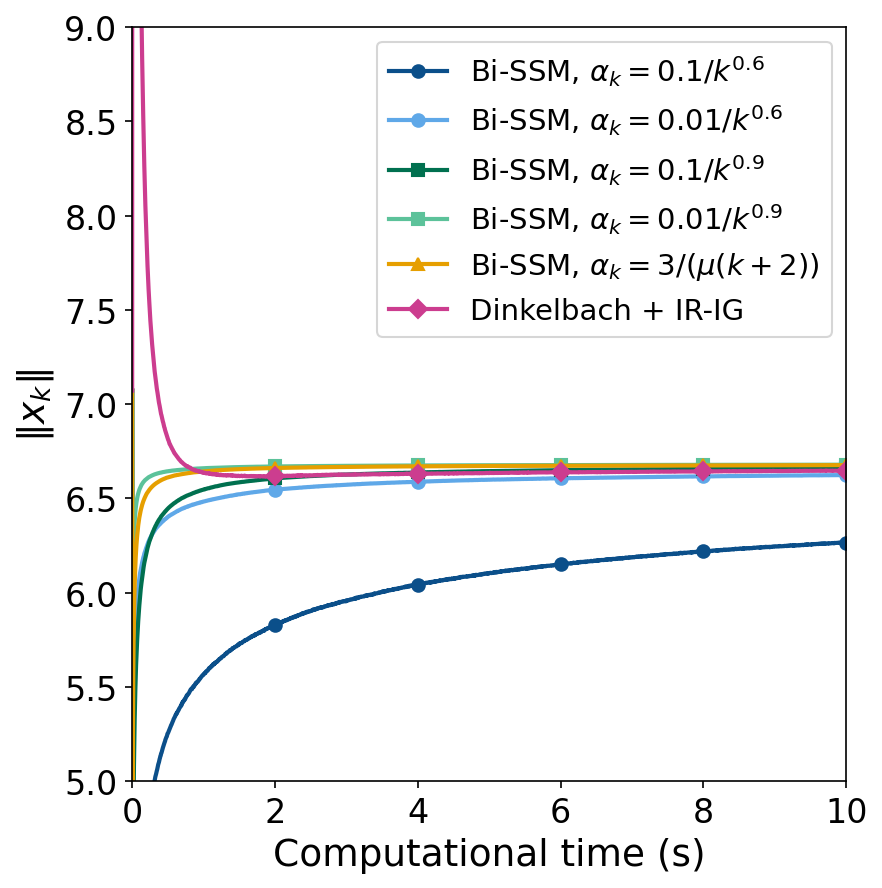}
        \caption{}
        \label{fig:over_norm_iter}
    \end{subfigure}
    \hspace{3mm}
    \begin{subfigure}[b]{0.3\textwidth}
        \centering
        \includegraphics[width=\textwidth]{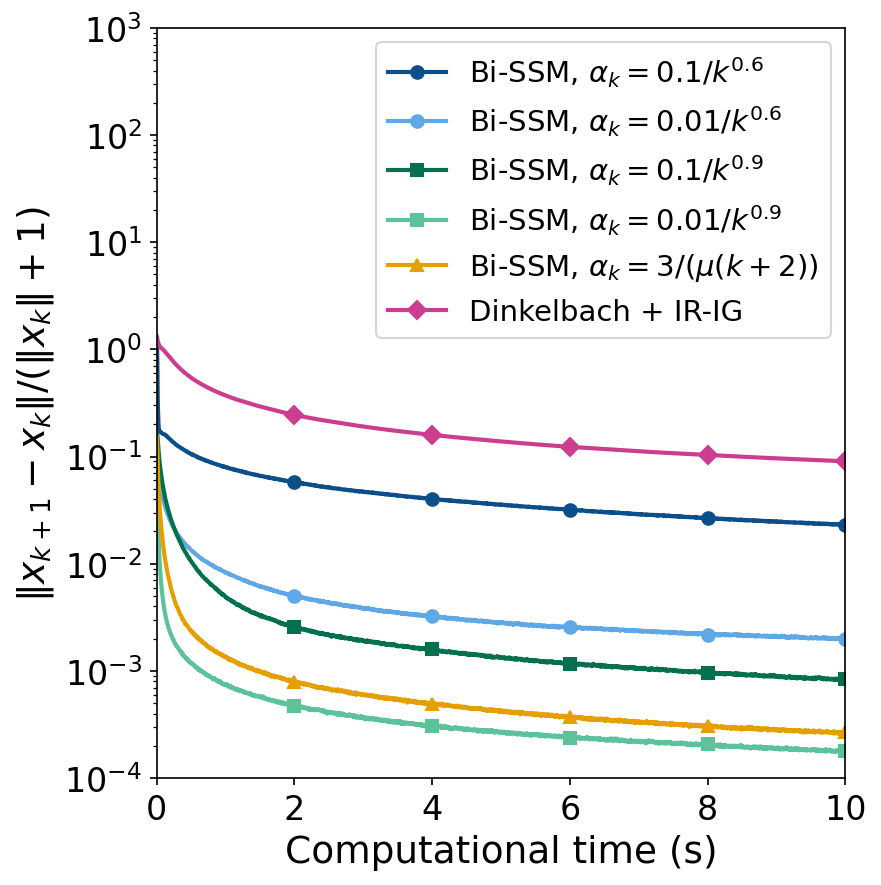}
        \caption{}
        \label{fig:over_rel_iter}
    \end{subfigure}

   \caption{Results in the overdetermined case ($n=50$, $m=1000$): 
        (a) outer-level
objective value, 
(b) inner-level gap,
(c) norm of the iterates,
and 
(d) relative change of the iterates.
Each curve shows the mean over $100$ random instances against
the computational time.}
    \label{fig:over}
\end{figure}

Figure \ref{fig:over} shows the four performance measures in the
overdetermined case. 
As shown in Figure~\ref{fig:over}(b) and (c), for the diminishing stepsizes, both a larger exponent $p$ and a smaller $\alpha_0$ lead to a faster decrease of the inner-level gap and of the relative change
of the iterates. Moreover, the step size $\alpha_k=3/(\mu(k+2))$, which
requires no tuning, performs comparably to the best diminishing step size. 
This similarity can be explained by the magnitudes of the step sizes. Since
$\mu=\lambda_{\min}(Q)\approx n=50$, we have
$3/(\mu(k+2))\approx 0.06/(k+2)$, which is of the same order as
$0.01/k^{0.9}$ and decreases at almost the same rate. 
In Figure \ref{fig:over}(a), the outer objective value $\theta_k$ of Dinkelbach + IR-IG  decreases, and that of all \nameref{algorithm1}
variants increases. Notice that $\theta_k$ increases even though \eqref{eq:outer} is a
minimization problem. This is because the iterates do not belong to $X$ at
the beginning, and points outside $X$ may attain ratios smaller than the optimal value. Hence,
once the inner-level gap becomes small, $\theta_k$ settles at a common value,
and the norms of the iterates in Figure \ref{fig:over}(d) stabilize within about two seconds. 

\subsection{Underdetermined case ($m < n$)}\label{under}
In this subsection, we take $n=1000$, $m=50$, and an $m\times n$ matrix $A$ with entries drawn
from the standard normal distribution. We set $\bv=A\hat{\xv}$, where the
entries of $\hat{\xv}$ are randomly generated from the uniform distribution on
$(0.5,1.5)$. Then the system $A\yv=\bv$ is consistent and, since
$\hat{\xv}\in X_0$, we have $h^*=0$. 
In this experiment, \nameref{algorithm1} uses $(\alpha_0,p)=(0.01,0.6)$, $(0.001,0.6)$, $(0.01,0.9)$, and
$(0.001,0.9)$, respectively, and Dinkelbach + IR-IG uses
$\gamma_0=0.01$ and $\lambda_0=0.01$.

\begin{figure}[htbp]
    \centering
    \begin{subfigure}[b]{0.3\textwidth}
        \centering
        \includegraphics[width=\textwidth]{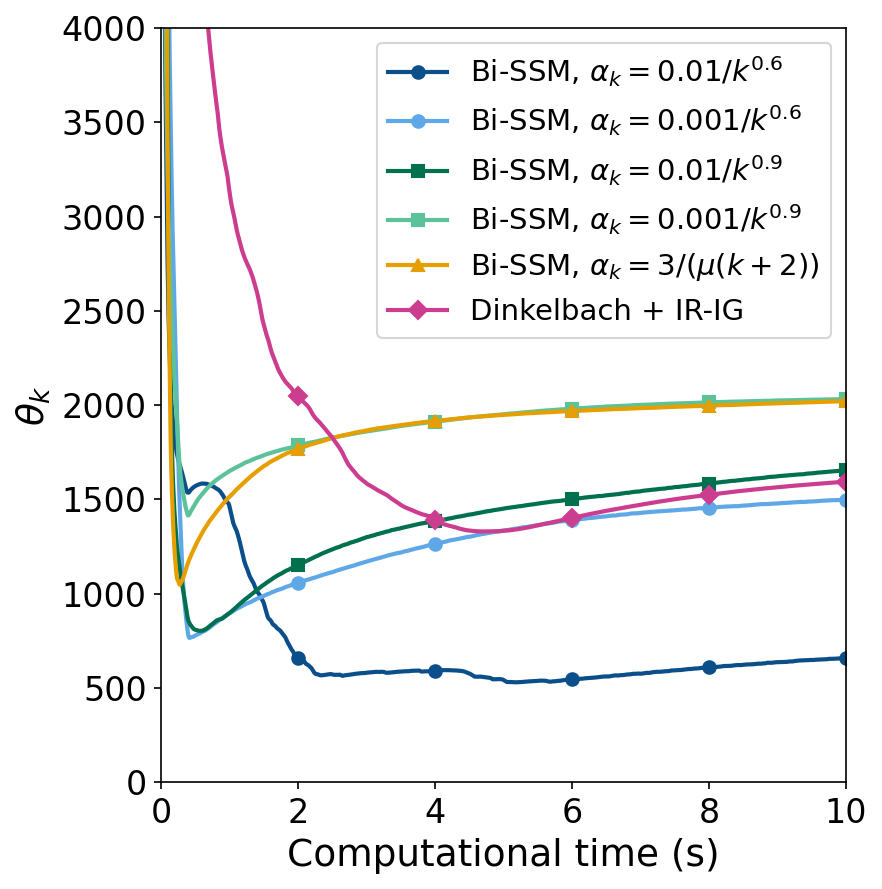}
        \caption{}
        \label{fig:under_obj_outer}
    \end{subfigure}
    \hspace{0.3cm}
    \begin{subfigure}[b]{0.3\textwidth}
        \centering
        \includegraphics[width=\textwidth]{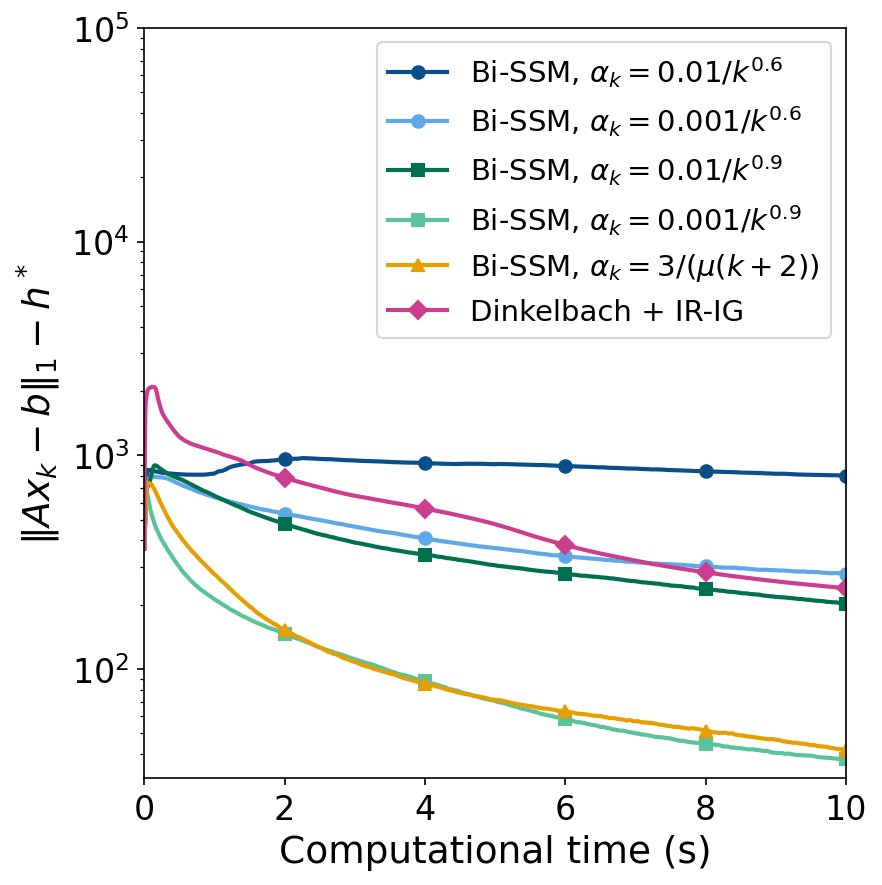}
        \caption{}
        \label{fig:under_gap_inner}
    \end{subfigure}

    \vspace{0.3cm} 

    \begin{subfigure}[b]{0.3\textwidth}
        \centering
        \includegraphics[width=\textwidth]{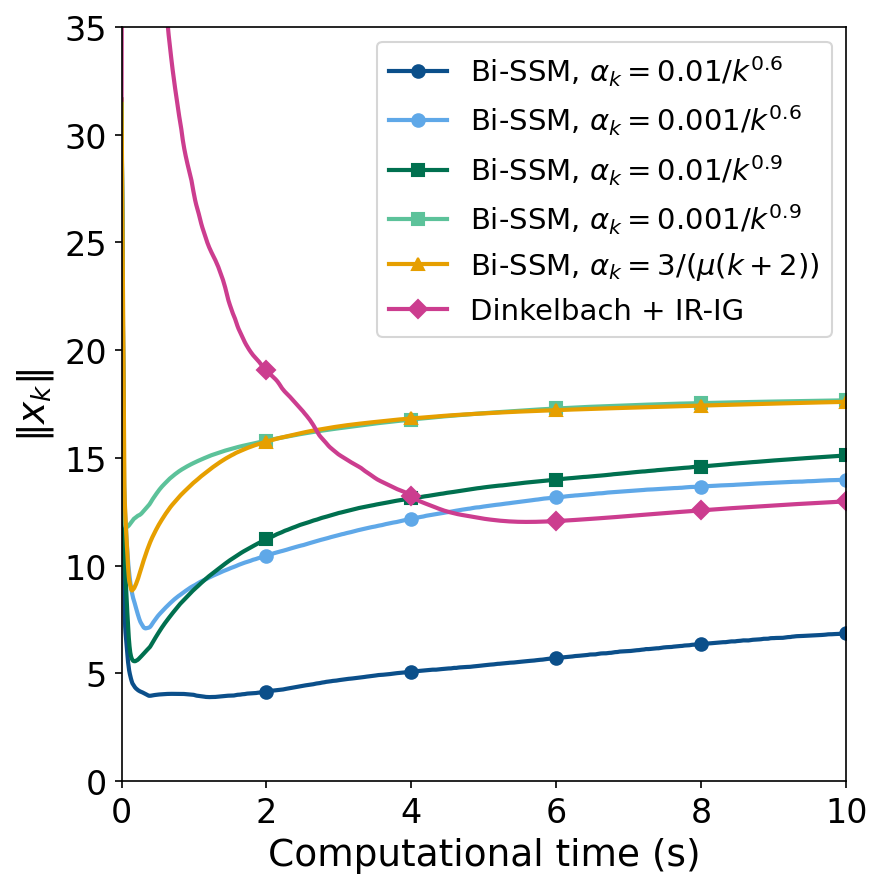}
        \caption{}
        \label{fig:under_norm_iter}
    \end{subfigure}
    \hspace{0.3cm}
    \begin{subfigure}[b]{0.3\textwidth}
        \centering
        \includegraphics[width=\textwidth]{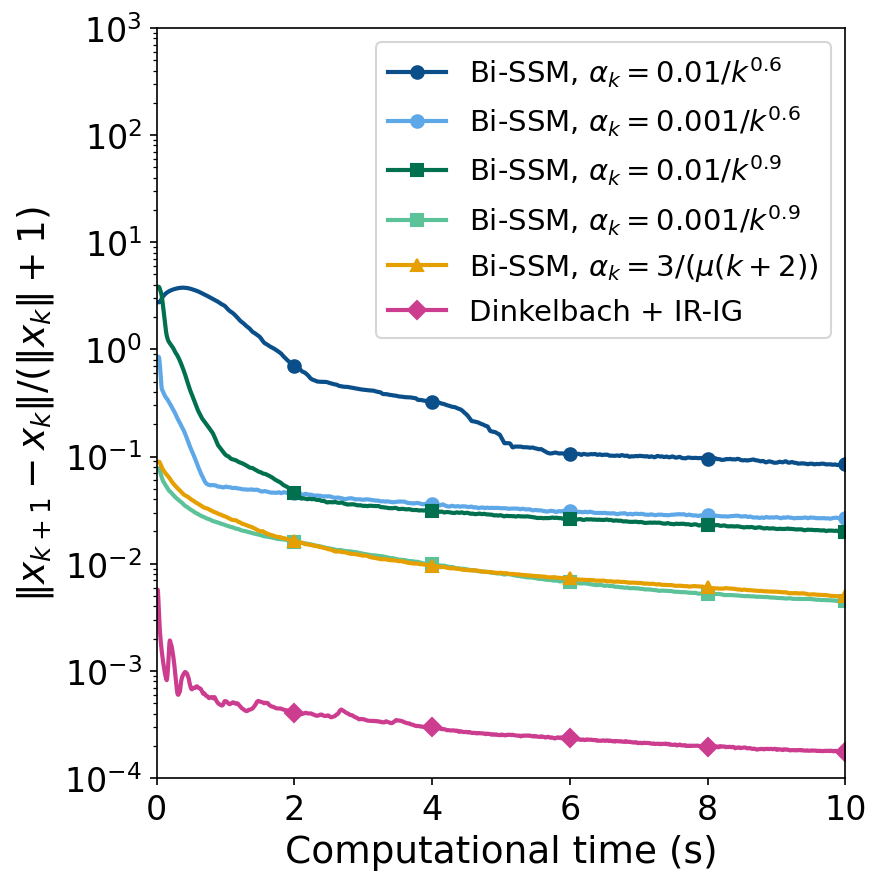}
        \caption{}
        \label{fig:under_rel_iter}
    \end{subfigure}

    \caption{Results in the underdetermined case ($n=50$, $m=1000$): 
        (a) outer-level
objective value,
(b) inner-level gap, 
(c) norm of the iterates,
and 
(d) relative change of the iterates.
Each curve shows the mean over $100$ random instances against
the computational time.}
    \label{fig:under}
\end{figure}

Figure \ref{fig:under} shows the results in the underdetermined case. As in the overdetermined case, \nameref{algorithm1} with $\alpha_k=0.001/k^{0.9}$ and \nameref{algorithm1} with
$\alpha_k=3/(\mu(k+2))$ perform best and behave very similarly. Since $\mu\approx n=1000$, the step size $3/(\mu(k+2))$ is again of the same order as $0.001/k^{0.9}$. Moreover, a larger exponent $p$ and a smaller $\alpha_0$ still lead to a faster decrease of the inner-level gap.

However, several differences can be observed. First, the inner-level gaps are larger, and several methods have not yet stabilized by the end of the run. Second, Dinkelbach + IR-IG performs better relative to the other methods. In particular, its inner-level gap in Figure \ref{fig:under}(b) is comparable to that of \nameref{algorithm1} with $\alpha_k=0.01/k^{0.9}$. Notice that Dinkelbach + IR-IG attains
the smallest relative change of the iterates in Figure \ref{fig:under}(c), although its inner-level gap is not the smallest. Hence, a small relative change does not necessarily indicate that the iterates are close to a solution.

\section{Conclusion}\label{sec:conclusion}

This paper focuses on a simple bilevel optimization problem with a special structure, in which all involved functions are possibly nonsmooth. The outer-level problem is a fractional program whose objective has a convex numerator and a concave denominator, while the inner-level objective function is convex.
We have proposed an iterative method based on the projected subgradient method and established its convergence to an optimal solution of the considered problem. Under additional assumptions, we have further shown that the entire generated sequence converges and that the rate of convergence can be improved. We have also shown that strong convexity of the numerator, together with suitable additional assumptions, allows the boundedness assumption on the constraint set to be removed. Furthermore, we have extended our framework to the case of a finite sum of ratios by developing a federated learning approach based on a combination of incremental and distributed frameworks.
In this setting, we have shown that the limit inferior of the outer-level objective function values is bounded above by the sum of the optimal value and an error term. Finally, we have presented numerical experiments to evaluate the behavior of the proposed method, illustrating the effect of the stepsize and comparing its performance with that of an existing method.

Owing to the subgradient-type nature of the proposed method, most of our convergence analysis relies on a specific inner stepsize, namely a modified Polyak's stepsize rule, which requires knowledge of the optimal value of the inner-level problem. This requirement may be restrictive in some applications. In addition, the bilevel structure of the problem requires further assumptions, such as a weak sharp minima condition on the inner-level problem or strong convexity of the outer-level numerator function. Relaxing these assumptions and designing a stepsize rule that does not require the inner-level optimal value are interesting directions for future research.

\bibliographystyle{abbrv} 
\bibliography{BiSSM-bib}   

\end{document}